\documentclass[a4paper,twoside, 11pt]{amsart}
\usepackage[utf8]{inputenc}
\usepackage[T1]{fontenc}
\usepackage[british]{babel}
\usepackage{amssymb,amsmath,amsthm,amscd,amsfonts,graphics}
\usepackage{mathrsfs}
\usepackage{enumerate}
\usepackage{verbatim}
\usepackage{lmodern}
\usepackage[all]{xy}
\usepackage{xcolor}
\usepackage{enumerate}
\usepackage{hyperref}

\theoremstyle{definition}
\newtheorem{thm}{Theorem}[section]
\newtheorem{cor}[thm]{Corollary}
\newtheorem{lem}[thm]{Lemma}
\newtheorem{prop}[thm]{Proposition}

\newtheorem{defn}[thm]{Definition}

\newtheorem{example}[thm]{Example}
\theoremstyle{remark}
\newtheorem{rem}[thm]{Remark}
\numberwithin{equation}{section}

\newcommand{\R}{\mathbb{R}}
\newcommand{\N}{\mathbb{N}}

\newcommand{\C}{\mathbb{C}}

\newcommand{\fA}{\mathcal{A}}
\newcommand{\fB}{\mathcal{B}}

\newcommand{\fT}{\mathcal{T}}
\newcommand{\fL}{\mathcal{L}}

\newcommand{\Lc}{\mathrm{Ly}}

\newcommand{\F}{\mathcal{F}}

\newcommand{\G}{\mathbb{G}}

\newcommand{\Rep}{\mathrm{Rep}}
\newcommand{\Irr}{\mathrm{Irr}}
\newcommand{\id}{\mathrm{id}}
\newcommand{\Prob}{\mathrm{Prob}}
\newcommand{\fP}{\mathcal{P}}
\newcommand{\fH}{\mathcal{H}}
\newcommand{\vN}{\mathrm{vN}}

\renewcommand{\subset}{\subseteq}

\author[Anderson-Sackaney]{Benjamin Anderson-Sackaney}
\address{Department of Mathematics and Statistics, University of Victoria, Victoria, British Columbia, V8W 2Y2, Canada}
\email{bandersonsackaney@uvic.ca}
\thanks{BA-S was supported by NSERC grants Discovery RGPIN-2026-04876 and Discovery Launch DGECR-2026-00022.}

\author[Jang]{Beomrae Jang}
\address{Department of Mathematical Sciences and the Research Institute of Mathematics, Seoul National University, Gwanak-ro 1, Gwanak-gu, Seoul 08826, Republic of Korea}
\email{bl0108@snu.ac.kr}
\thanks{.}

\title[Entropies and Poisson boundaries of quantum groups]
{Entropies and Noncommutative Poisson boundaries of discrete quantum groups}

\begin{document}

\begin{abstract}
    Using entropy in the sense of Das and Peterson, we introduce Furstenberg entropy of a von Neumann algebraic stationary action of a unimodular discrete quantum group and use it to study Zimmer amenability. We do this by adapting the framework recently established by the first author and coauthors and used for studying Zimmer amenable actions of groups with rapid decay. This is the first application of entropy to Zimmer amenability of this kind in the quantum groups setting. We also investigate subtleties that arise in the noncommutative setting, as shown to exist by the second author and coauthors for classical groups acting on noncommutative von Neumann algebras. We introduce relative Zimmer amenability and show it, under certain natural assumptions, is a suitable replacement for Zimmer amenability in desired theorems related to entropy, thus establishing new results even for classical groups.
\end{abstract}

\maketitle

\tableofcontents

\section{Introduction}

Group amenability was a certain fixed point property introduced by von Neumann \cite{vN29} to study certain paradoxical decompositions and has since played a prominent role at the confluence between groups, dynamics, probability, and operator algebras. Generalizing this notion, Zimmer amenability of a locally compact group action on a von Neumann algebra \cite{A79, A82} is important for studying von Neumann algebraic crossed products. In the case of stationary actions, it has found deep connections between entropy, representation theory, and Poisson boundaries.

Here, $G$ is a discrete group, $\mu$ is a probability measure on $G$, $(X,\nu)$ is a $\mu$-stationary space, $h_\mu(\nu)$ is Furstenberg entropy, and $h(\mu)$ is Avez entropy (e.g. see \cite{ADSW24}). Note that $h(\mu)\geq h_\mu(\nu)$ and maximal Furstenberg entropy refers to the condition where $h_\mu(\nu) = h(\mu)$.

In \cite{ADSW24}, a new framework was built using techniques from Harmonic analysis to compute various asymptotic quantities associated to random walks on groups, with particular attention to Avez and Furstenberg entropy. This framework was then used to characterize Zimmer amenability of the action of $G$ on $(X,\nu)$ with weak containment of the associated Koopman representation $\pi_X$ in the left regular representation $\lambda$ and as well with maximal Furstenberg entropy, provided that $G$ has the property of rapid decay and other natural conditions are satisfied. This was done by proving weak containment of $\pi_X$ in $\lambda$ implies maximal Furstenberg entropy, where it was already known that maximal Furstenberg entropy implies Zimmer amenability by \cite[Theorem 4.4]{FG10} and \cite[Corollary C]{AEG94}. Conversely, Zimmer amenability generally implies weak containment of $\pi_X$ in $\lambda$ by \cite[Theorem 4.3.1]{A03}. Note that weak containment of $\pi_X$ in $\lambda$ does not generally imply Zimmer amenability and Zimmer amenability does not generally imply maximal Furstenberg entropy (see \cite{A03, ADSW24}).\\

Essentially all of the above notions have now been generalized to the noncommutative setting. Das and Peterson introduced and studied in \cite{DP22} the notion of a Poisson boundary of a tracial von Neumann algebra $(M,\tau)\subseteq (B(L^2(M,\tau)),\varphi)$, where $\varphi\in S(B(L^2(M,\tau)))$ is a normal extension of the tracial state $\tau$. As part of their study, they introduced Furstenberg entropy of an inclusion of von Neumann algebras $(M,\tau)\subseteq (A,\zeta)$ where $\zeta$ is a normal faithful extension of $\tau$. The theory was developed further by Zhou in \cite{Zho24a, Zho24b, Zho24c, Zho25}.

Now, we will let $(N,\nu)$ denote a von Neumann algebra $N$ on which $G$ acts by normal $*$-automorphisms together with a faithful normal $\mu$-stationary state $\nu$.

We recover the classical notions by setting $(M,\tau) = (\vN(G), \tau)$, where $\tau$ is the canonical trace on $\vN(G)$, and $(A,\tilde{\nu}) = (L^\infty(X,\nu)\rtimes G, \tilde{\nu})$, where $\tilde{\nu}$ is the dual normal state on $L^\infty(X,\nu)\rtimes G$ of $\nu$. Here, the Furstenberg entropy of the inclusion $(M,\tau)\subseteq (A,\tilde{\nu})$ is equal to $h_\mu(\nu)$. Thus, we can consider a natural noncommutative analogue of Furstenberg entropy for groups acting on von Neumann algebras by replacing $L^\infty(X,\nu)$ with $(N,\nu)$. In \cite{Jan26}, the second author, along with Lee and Samei, generalized the framework in \cite{ADSW24} to the noncommutative setting above and defined a noncommutative Koopman representation $\pi_N$ associated to $(N,\nu)$ for tracial $\nu$. They showed that if we have that $G$ has rapid decay and $\mu$ has a certain finiteness condition, then weak containment of $\pi_N$ in $\lambda$ implies maximal Furstenberg entropy. On the other hand, it was shown that maximal Furstenberg entropy does not generally imply Zimmer amenability for non-tracial $\nu$ while it does for tracial $\nu$. Indeed, a non-amenable discrete group $G$ never acts amenably on $N = \fH_\mu \rtimes G$ by \cite[Corollary 6.3]{DR26}, however, as demonstrated in \cite[Example 3.21]{Jan26}, such examples can have maximal Furstenberg entropy.\\

Amenability and Zimmer amenability is, very recently, now an established notion for locally compact quantum groups \cite{DCDR24}, with the introduction of Zimmer amenability for discrete quantum groups due to Moakhar in \cite{M18}. As expected, in the quantum setting Zimmer amenability plays an important role in the operator algebraic properties of crossed products (see e.g. \cite{DR26}). In \cite{DCDR24, DCDR25}, characterizations of Zimmer amenability in terms of equivariant correspondences and certain approximation arguments were found.

In this work we study Zimmer amenability and associated entropies in the context of unimodular discrete quantum groups. Here $\G$ will be a unimodular discrete quantum group, $\mu\in \Prob(\G)$ a normal state on $\ell^\infty(\G)$ and $(N,\nu)$ a $\mu$-stationary $\G$-dynamical system. Furstenberg entropy $h_\mu(\nu)$ is defined to be the Furstenberg entropy in the sense of Das and Peterson in \cite[Section 5.2]{DP22} of the inclusion $(L^\infty(\hat\G),h)\subseteq (N\rtimes\G, \Omega)$, where $\hat\G$ is the dual compact quantum group, $h$ is the (tracial) Haar state and $\Omega$ is the dual normal state of $\nu$. Often we will require the additional assumption that $\mu\in \Prob(\Irr(\hat\G))\subseteq \Prob(\G)$. We define Avez entropy $h(\mu)$ in Definition~\ref{Shannon and Avez Entropy} and show it always dominates $h_\mu(\nu)$ (Theorem~\ref{Entropies and Dynamical Systems}). Shannon and Avez entropies of normal states on discrete quantum groups were considered in \cite{CK14, HI98} but their connection with Zimmer amenability has not yet been studied. Our work initiates this connection.

Generalizing the work in \cite{ADSW24}, we develop a framework to study Furstenberg and Avez entropy for $\G$ that have the property of rapid decay in the sense of \cite{V07}. We also associate a Koopman representation $\pi_N$ to $(N,\nu)$, which we believe is by itself an interesting development. Our main results are then the following:\\
~\\{\bf Proposition \ref{amenability implies weak containment}, Theorem~\ref{weak containment Implies Max Furstenberg Entropy}:} Suppose $(\G, \fL)$ has property RD and $\mu\in \Prob(\Irr(\hat\G))$ has finite $\log(1+\fL)$-moment and finite entropy. Suppose $\nu$ is $\mu$-stationary. Consider the following conditions:
\begin{enumerate}
    \item $\G$ acts amenably on $N$;
    \item $\pi_{N}\prec \lambda_{\G}$;
    \item $h_{\mu}(\nu)=h(\mu)$.
\end{enumerate}
We have that $(1)\implies (2)\implies (3)$.\\
~\\
We will briefly describe some of the elements of the proof of the above theorems. As part of our technical toolbox, we use the equivariant correspondences and approximation characterizations of Zimmer amenability from \cite{DCDR24, DCDR25}. The implication $(1)\implies (2)$ follows more-or-less immediately from their work. The most substantial part of our work is the proof of $(2)\implies (3)$. The arguments are adapted from the framework developed in \cite{ADSW24} where we emphasize that one of the key novelties of our work is the construction of $\pi_N$ in terms of the modular operator associated to $\Omega$.\\

In the case where $\G = G$ is a group, we have that $(X,\nu)$ is a measure preserving extension of the Poisson boundary if and only if Furstenberg entropy is maximal (see \cite{FG10}). An analogue of this equivalence was proved for non-commutative group actions in \cite{Jan26} where the measure preserving extension property is replaced with certain equivariant embeddings at the von Neumann algebraic level considered in \cite{Zho25}. We present a quantum analogue of this result.\\
~\\
{\bf Theorem~\ref{equiv. condis. for max Furstenberg entropy} (1) $\iff$ (5)}: Let $\G$ be a unimodular discrete quantum group, and let $(N, \alpha)$ be a $\G$-dynamical system. Let $\mu \in \Prob(\G)$ be nondegenerate with finite entropy. Let $\nu$ be a normal faithful $\mu$-stationary state on $N$. Then $h_{ \mu}(\nu)=h(\mu)$ if and only if there exists a state-preserving $(\Delta, \alpha)$-equivariant $*$-isomorphism $\fP_{0}:(\fH_{\mu}, \zeta_{\mu}) \to (N_{\mathrm{RN}}, \nu|_{N_{\mathrm{RN}}})$.\\
~\\
One of the key parts of our work is the construction of the $\G$-Radon-Nikodym factor of a $\G$-dynamical system $(N,\nu)$, denoted $N_{\mathrm{RN}}$. A related construction for discrete group actions was introduced in \cite{AJZ25, Jan26}.\\

Finally, we address the failure of maximality of Furstenberg entropy implying Zimmer amenability in the non-commutative setting. Already in \cite{Jan26} the second author, along with Lee and Samei, found a natural condition that when combined with maximal Furstenberg entropy implies Zimmer amenability. This condition is not so natural in the setting of discrete quantum groups. Rather than trying to find some analogue of this condition, we instead focus on some dynamical property, i.e., some weakened version of Zimmer amenability, that characterizes maximal Furstenberg entropy in some cases.

We introduce the notion of a relatively amenable action (see Definition~\ref{Relative Amenability Definition}). In the case where $N\subseteq\ell^\infty(\G)$ is a coideal, this notion is equivalent to relative amenability as it is defined e.g. in \cite{KKSV22, AK24}. Relative amenability is more robust than amenability as it often follows automatically from other conditions. Crucial for us is that relative amenability is always implied by maximality of Furstenberg entropy (Proposition~\ref{max Furstenberg entropy implies weak amenability}). Under certain natural conditions, we get the converse too.\\
~\\
{\bf Theorem~\ref{unique stationary case max Furstenberg entropy equiv. weak amenability}:} Let $\mu \in \Prob(\G)$ be nondegenerate with finite entropy. Let $(N,\alpha)$ be a $\G$-dynamical system with a normal faithful $\mu$-stationary state $\nu$. Suppose that $\fH_{\mu}$ is $\mu$-unique stationary. Then we have that $\alpha$ is relatively amenable if and only if $h_{\mu}(\nu)=h(\mu)$.\\

Now we give a brief description of the contents. Section 1 contains the introduction and Section 2 contains the preliminaries on locally compact quantum groups, rapid decay, noncommutative Poisson boundaries, and Zimmer amenability. In Section 3 we introduce the various entropies used in this work along with their fundamental results required for the rest of the paper. In Section 4 we review the use of equivariant correspondences in Zimmer amenability and introduce the Koopman representation associated to a stationary action of a unimodular discrete quantum group. Finally, Section 5 contains all of our main results.\\
~\\
{\bf Acknowledgments.} BA-S thanks Ebrahim Samei for some helpful comments and suggestions at a very early stage of this project. LLMs were used only for literature searches; all mathematical content and writing of this article was done by the human authors.

\section{Preliminaries}

\subsection{Locally compact quantum group and Discrete quantum group}
Let $\G$ be a locally compact quantum group (LCQG) in the sense of \cite{KV00} with associated quadruple $(L^\infty(\G), \Delta, \psi_L, \psi_R)$, where $L^{\infty}(\G)$ is a von Neumann algebra, $\Delta:L^{\infty}(\G) \to L^{\infty}(\G) \otimes L^{\infty}(\G)$ is a normal unital $*$-homomorphism, called the comultiplication, satisfying $(\Delta \otimes \id)\circ\Delta=(\id \otimes \Delta)\circ\Delta$, and $\psi_{L}$ and $\psi_{R}$ are the left and right Haar weights, respectively. Note that both $\psi_{L}$ and $\psi_{R}$ are unique up to scaling by a positive factor. Let $W\in L^\infty(\G)\otimes L^\infty(\hat\G)$ and $V\in L^\infty(\hat\G)'\otimes L^\infty(\G)$ denote the left and right fundamental unitaries, respectively. They satisfy
$$\Delta(x) = W^*(1\otimes x)W = V(x\otimes 1)V^*, \quad x\in L^\infty(\G).$$
Throughout the paper, $\otimes$ denotes the von Neumann algebra tensor product for von Neumann algebras and the Hilbert space tensor product for Hilbert spaces. We will use the following leg numbering notation: given $X\in N\otimes M$ we write $X_{12} = X\otimes 1$, $X_{23} = 1\otimes X$, and so on. The convolution product on $L^1(\G) := L^\infty(\G)_*$ is defined by
\begin{align*}
    f*g = (f\otimes g)\circ\Delta.
\end{align*}
We say that $\G$ is of Kac type if the antipode $S$ is bounded (equivalently $S^2 = \id$), and $\G$ is unimodular if $\psi_L = \psi_R$.

The dual of a LCQG $\G$ is denoted by $\hat\G$. We use the hat to denote the corresponding objects associated with $\hat\G$. For example, we let $\hat\Delta$, $\hat W$, and $\hat V$ denote the coproduct and the left and right fundamental unitaries of $\hat{\G}$, respectively. We adopt the convention that $\hat W = \sigma(W)^*$, where $\sigma : a\otimes b\mapsto b\otimes a$ is the flip map. We canonically identify the GNS Hilbert spaces $L^2(\G, \psi_{L}), L^2(\G, \psi_{R}), L^2(\hat{\G}, \hat{\psi}_{L})$ and $L^2(\hat{\G}, \hat{\psi}_{R})$, and simply write them as $L^2(\G)$. Under this identification, we regard, for example, $L^{\infty}(\G)$ as acting on $L^2(\hat{\G}, \hat{\psi}_{L})$. The opposite comultiplication $\hat{\Delta}^{\textrm{op}}$ is defined by $\hat{\Delta}^{\textrm{op}}=\sigma \circ \hat{\Delta}$. Its associated left fundamental unitary is $\hat{W}^{\textrm{op}} \in L^{\infty}(\hat{\G}) \otimes L^{\infty}(\G)'$.

A (left) $\G$-dynamical system is a pair $(N,\alpha)$, where $N$ is a von Neumann algebra and $\alpha : N\to L^\infty(\G)\otimes N$ is a (left) coaction, that is, a normal, injective, unital $*$-homomorphism satisfying $(\Delta\otimes\id)\circ\alpha = (\id\otimes\alpha)\circ\alpha$. We also write $\alpha:\G \curvearrowright N$, and regard $\alpha$ as an action of $\G$ on $N$. Define the convolution of a normal functional $\varphi\in N_*$ with $f\in L^1(\G)$ by
$$f * \varphi = (f\otimes \varphi)\circ\alpha.$$
A unital completely positive (UCP) map $\Psi:  N\to M$, where $(N,\alpha_N)$ and $(M,\alpha_M)$ are $\G$-dynamical systems, is called $(\alpha_N,\alpha_M)$-equivariant if $(\id\otimes \Psi)\circ\alpha_N = \alpha_M\circ\Psi$. When there's no risk of confusion, we will simply refer to such as maps as being equivariant. Some of our main examples of $\G$-dynamical systems are $(B(L^2(\G)),\Delta^l)$ and $(L^\infty(\hat\G), \Delta^l)$, where
\begin{align*}
    \Delta^l(T) = W^*(1\otimes T)W.
\end{align*}
We also consider the $\G$-dynamical system $(B(L^2(\G)), \Delta^{r})$, where
\begin{align*}
    \Delta^{r}(T)=V(T \otimes 1)V^{*}.
\end{align*}
The action induced by $\Delta^l$ is called the (left) adjoint action of $\G$ on $\hat\G$. There is an obvious right counterpart to a $\G$-dynamical system, and we shall consider both left and right $\G$-dynamical systems throughout the paper. We let $N^{\alpha}=\{x \in N : \alpha(x)=1 \otimes x \}$ denote the fixed point algebra of the $\G$-dynamical system $(N, \alpha)$. We let $N \rtimes_{\alpha} \G$ be the crossed product of $N$ with respect to $\alpha$, namely, the von Neumann subalgebra of $B(L^2(\G)) \otimes N$ generated by $\alpha(N)$ and $L^{\infty}(\hat{\G}) \otimes 1$. When the action is clear from the context, we will simply write $N \rtimes \G$. By \cite[Proposition 2.3]{KS15},
\begin{align*}
    \mathrm{span} \{\alpha(x) (a \otimes 1) : x \in N, \, a \in L^{\infty}(\hat{\G}) \}
\end{align*}
is weak$^{*}$-dense in $N \rtimes \G$.

We briefly recall the Tomita--Takesaki theory. One may refer to \cite{T03}. Let $M$ be a von Neumann algebra, and let $\omega$ be a normal faithful state on $M$. Considering the GNS representation $(\pi, H, \xi_{\omega})$ of $\omega$, we may assume that $M \subset B(H)$, and that $\omega(x)=\langle x \xi_{\omega}, \xi_{\omega}\rangle$, for $x \in M$. Then $\xi_{\omega}$ is a cyclic and separating vector for $M$, equivalently, $\overline{M\xi_{\omega}}=H$ and $\overline{M'\xi_{\omega}}=H$. Consider two anti-linear operators $S_0$ and $F_0$ with the dense domains $D(S_0)=M\xi_{\omega}$ and $D(F_0)=M'\xi_{\omega}$, defined by
\begin{align*}
    S_0x\xi_{\omega}&:=x^* \xi_{\omega}, \quad x \in M,\\F_0y\xi_{\omega}&:=y^*\xi_{\omega}, \quad y \in M'.
\end{align*}
Then these two operators $S_0$ and $F_0$ are closable. Let $S_{\omega}:=\overline{S_0}$ and $F_{\omega}=\overline{F_0}$.  Then $S_{\omega}^*=F_{\omega}$. Write the polar decomposition of $S_{\omega}$ by $S_{\omega}=J_{\omega}\nabla_{\omega}^{\frac{1}{2}}$. Then $J_{\omega}$ is an anti-linear operator satisfying $J_{\omega}^*=J_{\omega}$ and $J_{\omega}^2=1$, called the modular conjugation operator of $(M,\omega)$, and $\nabla_{\omega}$ is an invertible positive self-adjoint operator, called the modular operator of $(M, \omega)$. Also, $J_{\omega}\xi_{\omega}=\xi_{\omega}$ and $\nabla_{\omega}\xi_{\omega}=\xi_{\omega}$. We use similar notation for the Tomita--Takesaki theory where $\omega$ is instead a normal faithful semifinite weight, however, we only require the theory this generally for the Haar weights on unimodular discrete quantum groups.

Following \cite{V01}, we recall the unitary implementation of an action. Let $(N, \alpha)$ be a $\G$-dynamical system, and let $\nu$ be a normal faithful semifinite weight on $N$. Let $\tilde{\nu}$ denote the dual weight on $N \rtimes \G$, which is a normal faithful semifinite weight on $N \rtimes \G$. The unitary implementation of $\alpha$ is the unitary
\begin{align*}
    U=J_{\tilde{\nu}}(\hat{J} \otimes J_{\nu}) \in L^{\infty}(\G) \otimes B(L^2(N, \nu)),
\end{align*}
where $J_{\tilde{\nu}}, \hat{J}$, and $J_{\nu}$ are the modular conjugation operators of $(N \rtimes \G, \tilde{\nu}), (L^{\infty}(\hat{\G}), \hat{\psi}_{L})$, and $(N, \nu)$, respectively. It satisfies
\begin{align*}
    \alpha(x)=U(1 \otimes x)U^{*}, \quad x \in N, \quad \sigma_{t}^{\tilde{\nu}} \circ \alpha=\alpha \circ \sigma_{t}^{\nu}, \quad t \in \R, \quad  \text{and} \quad (\Delta \otimes \id)(U)=U_{23}U_{13}.
\end{align*}

Yamanouchi introduced in \cite{Y03b} the Radon--Nikodym derivative of an action of a locally compact quantum group on a von Neumann algebra, generalizing the Radon--Nikodym derivative of an action of a locally compact group on a von Neumann algebra defined by Conne's cocycle derivative. Let $(N, \alpha)$ be a $\G$-dynamical system. Let $\nu$ be a normal faithful semifinite weight on $N$. The Radon--Nikodym derivative derived from the action $\alpha$ and the weight $\nu$ is given by
\begin{align*}
    (d\nu \circ \alpha:d\nu)_{t}:=\nabla_{\tilde{\nu}}^{it}(\hat{\nabla}^{-it} \otimes\nabla_{\nu}^{-it}) \in L^{\infty}(\G) \otimes N, \quad t \in \R.
\end{align*}
Here, $\nabla_{\tilde{\nu}}, \hat{\nabla}$ and $\nabla_{\nu}$ are the modular operators associated with $(N \rtimes \G, \tilde{\nu}), (L^{\infty}(\hat{\G}), \hat{\psi}_{L})$ and $(N, \nu)$, respectively. For convenience, we write $D_{t}:=(d\nu \circ \alpha:d\nu)_{t}$. By  \cite[Theorem 3.7]{Y03a}, the adjoint of the Radon--Nikodym derivative satisfies the $\alpha$-cocycle property. That is,
\begin{align*}
    (\Delta \otimes \id)(D_{t}^{*})=(1 \otimes D_{t}^{*})(\id \otimes \alpha)(D_{t}^{*}), \quad t \in \R.
\end{align*}

When $\G$ is a discrete quantum group (DQG) in the sense of \cite{ER94,PW90,vDa96}, we write $L^{\infty}(\G)=\ell^{\infty}(\G)$. Let $\Prob(\G)$ be the set of normal states on $\ell^\infty(\G)$, and let $\ell^{1}(\G)=\ell^{\infty}(\G)_{*}$. For the dual compact quantum group (CQG) $\hat\G$, we will write $h = \hat\psi_L = \hat\psi_R$ and always normalize $h$ to be a state. Moreover,
\begin{align*}
    \ell^\infty(\G)\cong \bigoplus^{\ell^\infty}_{u\in \Irr(\hat\G)} B(H_u),
\end{align*}
where $\Irr(\hat\G)$ is the set of equivalence classes of irreducible corepresentations of $\hat\G$. Under this identification, we write $c_0(\G) \cong \bigoplus^{c_0}_{u\in \Irr(\hat\G)} B(H_u)$.

We identify $\Rep(\hat\G) = \Rep(\ell^\infty(\G))$ via $u\mapsto \pi_u$, where $\pi_u : \ell^\infty(\G)\to B(H_u)$ is the canonical representation. The set $\Irr(\hat\G)$ has the structure of a $C^*$-tensor category with its product given by $u\otimes v$, where $\pi_{u\otimes v} = (\pi_u\otimes \pi_u)\circ\Delta$, and its involution given by $\overline{u}$. In this case,
\begin{align*}
    \G  \textnormal{ is of Kac type } \iff \G \textnormal{ is unimodular } \iff  h  \textnormal{ is tracial.}
\end{align*}
Moreover, if $\G$ is of Kac type,
\begin{align*}
    \psi:=\psi_L = \psi_R = \mathrm{Tr} = \oplus_{u\in \Irr(\hat\G)}n_u \mathrm{tr}_u,
\end{align*}
where $n_u = \dim(H_u)$ and $\mathrm{tr}_u$ is the non-normalized trace on $B(H_u)$. Note that if $\G$ is of Kac type, the explicit formulas for the Haar weights give $\psi_L=\psi_R=\oplus_{u\in \Irr(\hat\G)}n_u \mathrm{tr}_u$. On the other hand, under the standard representation, $\ell^{\infty}(\G)$ acts by blockwise left multiplication on the Hilbert space $\bigoplus_{u \in \Irr(\hat{\G})}(H_u \otimes \overline{H_u})$. Thus, for any $x=(x_u)_u \in \ell^{\infty}(\G)_+$,
\begin{align*}
    \mathrm{Tr}(x)=\sum_{u}\mathrm{Tr}_{H_u \otimes \overline{H_u}}(x_u \otimes \id_{B(\overline{H_u})})=\sum_{u} \mathrm{tr}_{H_u}(x_u) \mathrm{tr}_{\overline{H_u}}(\id_{B(\overline{H_u})})=\sum_{u} n_u \mathrm{tr}_u(x_u).
\end{align*}
We also write $L^2(\G)=\ell^2(\G)$. Finally, using the identification $Z(\ell^\infty(\G)) \cong \ell^\infty(\Irr(\hat\G))$, we regard $\Prob(\Irr(\hat\G))\subseteq \Prob(\G)$.

Let $\G$ be a discrete quantum group, and let $(N, \alpha)$ be a $\G$-dynamical system. The dual action of $\alpha$ is the action $\hat{\alpha}$ of $(\hat{\G}, \hat{\Delta}^{\textrm{op}})$ on $N \rtimes \G$, defined by
\begin{align*}
    &\hat{\alpha}(\alpha(x))=1 \otimes \alpha(x), \quad x \in N,\\&\hat{\alpha}(a \otimes 1)=\hat{\Delta}^{\textrm{op}}(a) \otimes 1, \quad a \in L^{\infty}(\hat{\G}).
\end{align*}
By \cite[Theorem 2.7]{V01}, $\alpha(N)=(N \rtimes \G)^{\hat{\alpha}}$.

If $\G$ is a discrete quantum group, the dual weight associated with a state can be described explicitly. Let $(N, \alpha)$ be a $\G$-dynamical system. We have the canonical conditional expectation $E_{\alpha}$ from $N \rtimes \G$ onto $\alpha(N)$, defined by
\begin{align*}
    E_{\alpha}(x)=(h \otimes \id) \hat{\alpha}(x), \quad x \in N \rtimes \G.
\end{align*}
By \cite[Lemma 2.1]{KKM24}, $E_{\alpha}:(N \rtimes \G, \Delta^{l} \otimes \id) \to (\alpha(N), \Delta \otimes \id)$ is equivariant if and only if $\G$ is unimodular. Now let $\nu$ be a normal faithful state on $N$. Then the dual weight $\tilde{\nu}$ is given by
\begin{align*}
    \tilde{\nu}=\nu \circ \alpha^{-1} \circ E_{\alpha},
\end{align*}
and hence $\tilde{\nu}$ is a normal faithful state on $N \rtimes \G$.

Let $\G$ be a discrete quantum group, and let $(N, \alpha)$ be a $\G$-dynamical system. Let $\nu$ be a state on $N$, and let $\mu \in \Prob(\G)$. We say that $\nu$ is $\mu$-stationary if $\mu * \nu=\nu$, where $\mu * \nu:=(\mu \otimes \nu) \circ \alpha$. We say that $\nu$ is invariant if $f  * \nu=f(1) \nu$ for every $f \in \ell^{1}(\G)$.

We say that a discrete quantum group $\G$ is amenable if it admits a left invariant mean $m$, that is, $m$ is a state on $\ell^{\infty}(\G)$ such that
\begin{align*}
    m((f \otimes \id)\Delta(x))=f(1) m(x), \quad f \in \ell^1(\G), \, x \in \ell^{\infty}(\G).
\end{align*}

A finitely generated DQG is a pair $(\G,F)$, where $\G$ is a discrete quantum group and $F  = \overline{F} \subseteq \Irr(\hat\G)$ is a finite subset such that every irreducible $v\in \Irr(\hat\G)$ is a subrepresentation of a finite tensor product of elements of $F$. Equivalently, $(\hat\G, U)$ is a compact matrix quantum group, where $U = \oplus_{u\in F}u$.

\subsection{Weights, Length, and Rapid Decay}
We next recall the notion of length and property rapid decay in \cite{V07}. We restrict our attention to central length functions and omit the more general definition.
\begin{defn}
    A length function on $\Irr(\hat\G)$ is a function $\fL : \Irr(\hat\G)\to [0,\infty)$ such that
    \begin{enumerate}
        \item $\fL(1) = 0$;
        \item $\fL(\overline{u}) = \fL(u)$, for all $u\in \Irr(\hat\G)$;
        \item $\fL(z)\leq \fL(u)+\fL(v),$ for all $u,v,z\in \Irr(\hat\G)$ such that $z\subset u\otimes v$.
    \end{enumerate}
\end{defn}
\begin{rem}
    Let $(\G,F)$ be a finitely generated discrete quantum group. The word length of $\G$ with respect to $F$ is given by the length function $\fL_F$ on $\Irr(\hat\G)$ defined by setting
    $$\fL_F(u) = \min\{k : \exists v_1,\ldots, v_k\in F \textnormal{ such that } u\subset v_1\otimes \cdots \otimes v_k\}.$$
\end{rem}
The following notion of a weight was developed for locally compact quantum groups in \cite{LV24}. We consider only the special case of a central weight (which we will call a weight) in the setting of discrete quantum groups.
\begin{defn}
    A weight on $\G$ is a function $w : \Irr(\hat\G)\to [0,\infty)$ such that
    \begin{enumerate}
        \item $1\leq w(u)$ for all $u\in \Irr(\hat\G)$;
        \item $w(z)\leq w(u)w(v)$ for all $z,u,v\in\Irr(\hat\G)$ such that $z\subset u\otimes v$.
    \end{enumerate}
\end{defn}
Any weight $\omega$ identifies with the (unbounded) operator $(w(u)1_{H_u})_{u\in \Irr(\hat\G)}$. We will abuse notation and write $w = (w(u)1_{H_u})_{u\in \Irr(\hat\G)}$. The weights we consider will be of the following form.
\begin{defn}
    Let $\fL$ be a length function on $\Irr(\hat\G)$, and let $d\in \N$. The polynomial weight on $\G$ with respect to $(\fL,d)$ is the weight
    $$\fP^d_{\fL} : \Irr(\hat\G)\to [0,\infty), \quad \fP^d_{\fL}(u) = (1 + \fL(u))^d.$$
\end{defn}
The Fourier  transform is the linear map $\F : c_c(\G)\to C^*_r(\G)$ such that
$$\F(a)=(\psi \otimes \id)(W^{*}(a \otimes 1)), \quad a \in c_c(\G)$$
where $\bigoplus^{alg}_{u\in \Irr(\hat\G)} B(H_u) \cong c_c(\G)$. The following notion of Property RD was introduced in \cite[Proposition and Definition 3.5]{V07}.
\begin{defn}
    Let $(\G, \fL)$ be a DQG equipped with a central length function $\fL$. We say that $(\G,\fL)$ has the property of rapid decay (property RD) if there exist $C > 0$ and $d\in \N$ such that $\lVert\F(a)\rVert\leq C\lVert(1 + \fL)^d a\rVert_2$ for all $a\in c_c(\G)$.
\end{defn}

\subsection{Noncommutative Poisson Boundaries}
We recall the notion of a noncommutative Poisson boundary due to Izumi \cite{Izu02}. Let $N$ be a von Neumann algebra, and let $P : N\to N$ be a normal UCP map. We call $P$ a (noncommutative) Markov operator. An element $x\in N$ is said to be $P$-harmonic if $P(x) = x$, and let $H^\infty(N,P)$ denote the set of $P$-harmonic elements of $N$. Then there is a conditional expectation $E$, obtained as a cluster point of the sequence of maps $\Bigl(\frac{1}{n}\sum^{n}_{k=1} P^k \Bigr)_{n\in\N}$ such that $E(N) = H^\infty(N,P)$. We equip $H^\infty(N,P)$ with the structure of a von Neumann algebra via the Choi--Effros product $x \cdot y := E(xy)$. The resulting von Neumann algebra $H^\infty(N,P)$ is called the (noncommutative) Poisson boundary of $P$.

Let $\G$ be a discrete quantum group. If $(N,\alpha)$ is a $\G$-dynamical system and $\Psi : N\to N$ is an equivariant Markov operator, then $(H^\infty(N,\Psi),\alpha|_{H^\infty(N,\Psi)})$ is again a $\G$-dynamical system. Let $\mu\in \Prob(\G)$. We define the corresponding equivariant Markov operator
\begin{align*}
    L_\mu := (\id\otimes \mu)\circ\Delta : \ell^\infty(\G)\to \ell^\infty(\G).
\end{align*}
For simplicity, we write
\begin{align*}
    \fH_\mu = H^\infty(\ell^\infty(\G), L_\mu).
\end{align*}
We also consider the canonical normal $\mu$-stationary state $\zeta_{\mu}$ on $\fH_{\mu}$, defined by $\zeta_{\mu}:=\mu|_{\fH_{\mu}}$. If $\mu$ is nondegenerate, in the sense that for every nonzero positive element $x \in \ell^{\infty}(\G)$, there exists an integer $n \geq 1$ such that $\mu^{*n}(x)>0$, then $\zeta_{\mu}$ is a faithful state. This follows from the fact that for all $x \in \fH_{\mu}$ and $n \geq 1$,
$$\epsilon(x)=\epsilon(L_{\mu}^{n}(x))=\epsilon(L_{\mu^{*n}}(x))=(\epsilon \otimes \mu^{*n})\Delta(x)=\mu^{*n}(x),$$
and thus $\zeta_{\mu}(x)=\mu^{*n}(x)$ for all $x \in \fH_{\mu}$ and $n \geq 1$, where $\epsilon$ is the counit of $\G$. A $\mu$-boundary is a $\G$-dynamical system $(N,\alpha)$ together with a normal state $\nu_N\in S(N)$ such that the Poisson transform
\begin{align*}
    \fP_{\nu_N} : N\to \fH_\mu
\end{align*}
is a state-preserving injective $*$-homomorphism.

\subsection{Noncommutative dynamical theory}
We recall the noncommutative dynamical theory introduced by Das and Peterson \cite{DP22} and then further developed by Zhou \cite{Zho24a, Zho24b, Zho24c, Zho25}. Let $(M,\tau)$ be a tracial von Neumann algebra. A $\tau$-hyperstate is a state $\varphi\in S(N)$, where $M\subseteq N$ is an inclusion of von Neumann algebras, such that $\varphi|_M = \tau$. We denote the set of $\tau$-hyperstates on $N$ by $S_\tau(N)$. We call the above situation a $W^*$-inclusion $(M,\tau)\subset (N,\varphi)$, or say that $(N,\varphi)$ is a $W^*$-extension of $(M,\tau)$.

Now, let $(A,\varphi)$ be a $W^{*}$-extension of $(M, \tau)$. Let $e_M : L^2(A,\varphi)\to L^2(M,\tau)$ be the orthogonal projection onto $L^2(M,\tau)$. We define the $M$-bimodular UCP map
$$\fP_\varphi : A\to B(L^2(M,\tau)), \quad \fP_{\varphi}(T) = e_M Te_M, \qquad T\in A.$$
By \cite[Proposition 2.1]{DP22}, this correspondence gives a bijection between (normal) hyperstates on $A$ and (normal) $M$-bimodular UCP maps $A\to B(L^2(M,\tau))$. Given $\varphi_A\in S_\tau(A)$ and $\omega\in S_\tau(B(L^2(M,\tau)))$, the hyperstate convolution $\omega*\varphi_A\in S_\tau(A)$ is the hyperstate obtained by means of this bijection from the $M$-bimodular UCP map:
\begin{align*}
    \fP_{\omega}\circ\fP_{\varphi_A} =: \fP_{\omega*\varphi_A}.
\end{align*}
In particular, if both $\varphi_{A}$ and $\omega$ are normal hyperstates, then so is $\omega * \varphi_{A}$. We say $\varphi_A$ is $\omega$-stationary if $\omega*\varphi_A = \varphi_A$.

We say that $\varphi\in S_\tau(B(L^2(M,\tau)))$ is a regular hyperstate if $\fP_{\varphi}$ preserves the canonical trace on $M'$, and that  $\varphi\in S_\tau(B(L^2(M,\tau)))$ is a generating hyperstate if $M$ is the largest $*$-subalgebra of $B(L^2(M, \tau))$ contained in $H^{\infty}(B(L^2(M, \tau)), \fP_{\varphi})$. If  $\varphi \in S_\tau(B(L^2(M,\tau)))$ is normal, then using the standard form, these notions admit the following equivalent descriptions. For a normal hyperstate  $\varphi \in S_\tau(B(L^2(M,\tau)))$, by \cite[Proposition 2.8]{DP22} there exists a $\tau$-orthogonal sequence $\{z_{n}\} \in M$ such that $\underset{n}{\sum} \, z_{n}^{*} z_{n}=1$ and
\begin{align*}
    \varphi(T)=\sum_{n} \langle T \Lambda_{\tau}(z_{n}^{*}), \Lambda_{\tau}(z_{n}^{*}) \rangle, \quad T \in B(L^2(M, \tau)).
\end{align*}
We call this the standard form of $\varphi$. By \cite[Proposition 2.5]{DP22}, $\varphi$ is regular if and only if $\underset{n}{\sum} \, z_{n}z_{n}^{*}=1$, and $\varphi$ is generating if and only if the unital $*$-algebra generated by $\{z_{n}\}$ is weakly dense in $M$. Following the definition in the paragraph preceding \cite[Proposition 2.9]{DP22}, we also say that $\varphi$ is strongly generating if the unital algebra generated by $\{z_{n}\}$ is weakly dense in $M$.

Let $\varphi\in S_\tau(B(L^2(M,\tau)))$ be a normal hyperstate, and let
\begin{align*}
    \fB_\varphi := H^\infty(B(L^2(M, \tau)), \fP_\varphi)
\end{align*}
be the induced Poisson boundary, which contains $M$ as a subalgebra. Let $\mathcal{P}:\mathcal{B}_{\varphi} \to B(L^2(M, \tau))$ be the imbedding of $\mathcal{B}_{\varphi}$ into $B(L^2(M,\tau))$. We obtain the normal hyperstate
\begin{align*}
    \zeta_\varphi := \varphi\circ\fP \in S_{\tau}(\fB_{\varphi}),
\end{align*}
called the stationary state. This stationary state $\zeta_{\varphi}$ is $\varphi$-stationary. Moreover, $\zeta_{\varphi}$ is a faithful hyperstate whenever $\varphi$ is a normal strongly generating hyperstate (\cite[Proposition 2.9]{DP22}). By \cite[Proposition 2.4]{DP22}, $\fB_{\varphi}$ is injective. Following \cite[Definition 3.7]{Zho24b}, a $\varphi$-boundary $(\fB_0, \zeta_0)$ is an intermediate $W^*$-inclusion
\begin{align*}
    (M,\tau)\subseteq (\fB_0, \zeta_0)\subseteq (\fB_\varphi,\zeta_\varphi).
\end{align*}

Following \cite[Section 5]{DP22}, we now consider several notions of entropy.
\begin{defn}
    Given a normal hyperstate $\varphi\in S_\tau(B(L^2(M,\tau)))$, the entropy of $\varphi$ is defined by
    $$H(\varphi) = -\mathrm{Tr}(A_\varphi\log(A_\varphi)),$$
    where $A_\varphi$ is the trace-class operator corresponding to $\varphi$, that is, $\varphi(T)=\mathrm{Tr}(A_{\varphi}T)$ for every $T \in B(L^2(M, \tau))$. The Avez entropy of a normal regular hyperstate $\varphi\in S_\tau(B(L^2(M,\tau)))$ with $H(\varphi)<\infty$ is defined by
    $$h(\varphi) = \lim_{n\to\infty}\frac{1}{n}H(\varphi^{*n}).$$
\end{defn}
By \cite[Theorem 5.1]{DP22},
\begin{align*}
    H(\varphi*\omega)\leq H(\varphi) + H(\omega)
\end{align*}
for any normal regular hyperstates $\varphi, \omega \in S_{\tau}(B(L^2(M, \tau)))$. Consequently, the above limit always exists when $\varphi$ is a normal regular hyperstate with $H(\varphi)<\infty$.

Let $A$ be a von Neumann algebra containing $M$, and let $\zeta \in S_{\tau}(A)$ be a normal faithful $\varphi$-stationary hyperstate. Let $\varphi\in S_{\tau}(B(L^2(M,\tau)))$ be a normal hyperstate. Let $\nabla_{\zeta}:L^2(A, \zeta) \to L^2(A, \zeta)$ denote the associated modular operator.
\begin{defn}
    The Furstenberg entropy of the inclusion $(M,\tau)\subset (A,\zeta)$ with respect to $\varphi$ is defined by
    $$h_\varphi(A,\zeta) = -\varphi(e_M\log(\nabla_\zeta) e_M).$$
\end{defn}

The fundamental properties of this entropy were established in \cite[Section 5]{DP22} and \cite[Section 3]{Zho24b}. Suppose that $\varphi \in S_{\tau}(B(L^2(M, \tau)))$ is a normal regular hyperstate with $H(\varphi)<\infty$. Then, by \cite[Corollary 5.13]{DP22},
\begin{align*}
    h_{\varphi}(A, \zeta) \leq h(\varphi).
\end{align*}
If we further assume that $\varphi$ is strongly generating, then, by \cite[Theorem 3.3]{Zho24b},
\begin{align*}
    h_{\varphi}(\mathcal{B}_{\varphi}, \zeta_{\varphi})=h(\varphi).
\end{align*}
Moreover, $\mathcal{B}_{\varphi}$ is trivial in the sense that $\mathcal{B}_{\varphi}=M$, if and only if $h(\varphi)=0$ (\cite[Corollary 3.9]{Zho24b}).

Let $A$ be a von Neumann algebra containing $M$, and let $\zeta \in S_{\tau}(A)$ be a normal faithful hyperstate. Following \cite[Definition 3.4]{Zho24b}, we define the noncommutative Radon--Nikodym factor of $(A, \zeta)$.
\begin{defn}\label{RN Factor Definition}
    The noncommutative Radon--Nikodym factor of $(A, \zeta)$ is defined to be
    \begin{align*}
        (A, \zeta)_{\mathrm{RN}}:=(A_{\mathrm{RN}}, \zeta|_{A_{\mathrm{RN}}}),
    \end{align*}
    where $A_{\mathrm{RN}}$ is the von Neumann subalgebra of $A$ generated by $\{ \sigma_{t}^{\zeta}(x) : x \in M, \,  t \in \R \}$, and $\{ \sigma_{t}^{\zeta} \}_{t \in \R}$ is the modular automorphism group of $(A, \zeta)$.
\end{defn}
By \cite[Theorem 3.6]{Zho24b}, if $\varphi \in S_{\tau}(B(L^2(M, \tau)))$ is a normal regular strongly generating hyperstate, $h_{\varphi}(A, \zeta)<\infty$ and $(A_{0}, \zeta_{0})$ is an intermediate von Neumann algebra such that $(M, \tau) \subset (A_{0}, \zeta_{0}) \subset (A, \zeta)$, then $h_{\varphi}(A_{0}, \zeta_{0})=h_{\varphi}(A, \zeta)$ if and only if $(A_{0}, \zeta_{0})_{\mathrm{RN}}=(A, \zeta)_{\mathrm{RN}}$. Following \cite[Definition 4.1]{Zho25}, we say that $(A, \zeta)$ is RN-irreducible if $A_{\mathrm{RN}}=A$. If $\varphi \in S_{\tau}(B(L^2(M, \tau)))$ is a normal regular strongly generating hyperstate, then any $\varphi$-boundary $(\fB_0,\zeta_0)$ is RN-irreducible. This fact was explicitly stated in \cite[Example 4.2]{Zho25}. Instead of relying on the explanation in \cite[Example 4.2]{Zho25}, we give a direct proof using arguments similar to those in \cite[Proof of Theorem 3.8]{Zho24b}. Since $(\fB_0)_{\mathrm{RN}}$ is invariant under the modular automorphism group $\sigma_t^{\zeta_0}$, \cite[Theorem, p.~309]{Tak72} yields the normal conditional expectation $E:\fB_0\to(\fB_0)_{\mathrm{RN}}$. Since $E$ is $M$-bimodular, it follows from \cite[Theorem 4.1]{DP22} that $E=\id_{\fB_0}$. Hence, $\fB_0=(\fB_0)_{\mathrm{RN}}$.

\subsection{Amenable actions of discrete quantum groups on von Neumann algebras}\label{subsection amenable action}
Let $\G$ be a discrete quantum group, and let $(N, \alpha)$ be a $\G$-dynamical system. Following \cite[Definition 4.1]{M18}, we say that $\alpha$ is amenable if there exists an equivariant conditional expectation
\begin{align*}
    E : (\ell^{\infty}(\G) \otimes N, \Delta \otimes \id) \to (\alpha(N), \Delta \otimes \id),
\end{align*}
that is, $(\id \otimes E)(\Delta \otimes \id)=(\Delta \otimes \id)E$. By \cite[Remark 4.2]{M18}, this definition extends the classical notion of an amenable action of a discrete group on a von Neumann algebra introduced in \cite{A79}. With \cite[Proposition 5.1]{M18} it was shown that $\Delta : \G \curvearrowright \ell^{\infty}(\G)$ is always amenable, and with \cite[Theorem 5.4]{M18} it was shown that for every $\mu \in \Prob(\G)$, the action $\Delta : \G \curvearrowright \fH_{\mu}$ is also amenable. By \cite[Remark 4.3]{M18}, the trivial action of $\G$ on $\C$ is amenable if and only if $\G$ is amenable. By \cite[Theorem 4.7]{M18}, if $\G$ is unimodular, then $\G$ is amenable if and only if the action $\alpha : \G \curvearrowright N$ is amenable and $N$ admits an invariant state. Although \cite[Theorem 4.7]{M18} states that this characterization holds for any discrete quantum group $\G$, it was remarked in \cite{AK24} that the proof only works when $\G$ is unimodular.

\section{Several Quantum Entropies}

In this section, we consider several quantum entropies.

\subsection{Entropy and Asymptotic entropy}

We begin by defining entropy and asymptotic entropy for discrete quantum groups using the noncommutative notions introduced in \cite{DP22}. Let $\G$ be a unimodular discrete quantum group. Let $\mu\in \Prob(\G)$. Recall that $B(\ell^2(\G))\cong \ell^\infty(\G)\rtimes\G$, and thus there is a canonical normal conditional expectation $E:B(\ell^2(\G))\to \ell^\infty(\G)$. Consequently, there is a canonical completely isometric algebra homomorphism
\begin{align*}
    \iota : \ell^1(\G)\to B(\ell^2(\G))_*\cong \fT(\ell^2(\G))
\end{align*}
satisfying $\iota(f)|_{\ell^\infty(\G)} = f$, which is given by the pre-adjoint of the canonical conditional expectation $E:B(\ell^2(\G)) \to \ell^{\infty}(\G)$  (cf. \cite[Corollary 4.4]{KN13}). Throughout the paper, for $f\in \ell^1(\G)$, we let $A_f\in \mathcal{T}(\ell^2(\G))$ denote the corresponding trace-class operator. By a slight abuse of notation, we also identify $\mu\in \Prob(\G)$ with its canonical extension to $\mathcal{T}(\ell^2(\G))$.

Extending the corresponding notions for classical discrete groups, we make the following definitions.
\begin{defn}\label{Shannon and Avez Entropy}
    The Shannon entropy of $\mu \in \Prob(\G)$ is defined by
    $$H(\mu) = -\mu(\log(A_\mu)) = -\mathrm{Tr}(A_\mu\log(A_\mu))= -\underset{u\in \Irr(\hat\G)}{\sum} n_u \mathrm{tr}_u(A_\mu\log(A_{\mu}
        )).$$
    The Avez entropy of $\mu \in \Prob(\G)$ with $H(\mu)<\infty$ is defined by
    $$h(\mu) = \underset{n \to \infty}{\lim}\frac{1}{n} H(\mu^{*n}).$$
\end{defn}
\begin{rem}
    We require unimodularity in order to have the equality $-\mu(\log(A_\mu)) = -\mathrm{Tr}(A_\mu\log(A_\mu))$. Note that when $\mu\in \Prob(\Irr(\hat\G))$, $A_\mu = \Bigl(\frac{\mu(u)}{n_u^{2}}\Bigr)_{u\in \Irr(\hat{\G})}$, and hence
    $$H(\mu) = -\sum_{u\in \Irr(\hat\G)} \mu(u)\log \Bigl(\frac{\mu(u)}{n_u^2}\Bigr).$$
    Both this notion of entropy and the corresponding asymptotic entropy were considered in \cite{HI98, CK14}.
\end{rem}

We will now show that the Shannon entropy and the Avez entropy of $\mu$ coincide with the entropy and the Avez entropy, respectively, of a certain hyperstate on $B(\ell^2(\G))$. Consequently, the remaining results of \cite{DP22} apply in our setting. In particular, the limit defining $h(\mu)$ always exists.

Consider the extended Markov operator induced by the adjoint action
\begin{align*}
    \Theta(\mu) : B(\ell^2(\G))\to B(\ell^2(\G)), \quad \Theta(\mu)(T) = (\id\otimes\mu)(V(T\otimes 1)V^*),
\end{align*}
and the corresponding $h$-hyperstate $\omega_{1,1}\triangleleft \mu(T) = \omega_{1,1}(\Theta(\mu)(T))$. Here, $\omega_{1,1} = \langle (\cdot)1,1\rangle$ denotes the vector state on $L^2(\hat\G) \cong \ell^2(\G)$ whose restriction to $L^\infty(\hat\G)$ coincides with $h$. Since $V\in L^\infty(\hat\G)'\otimes \ell^\infty(\G)$, $\Theta(\mu)$ is an $L^\infty(\hat\G)$-bimodular map. Therefore, by the definition of the maps $\fP_{\omega_{1,1}\triangleleft\mu}$, together with \cite[Proposition 2.1]{DP22}, we have
\begin{align*}
    \fP_{\omega_{1,1}\triangleleft\mu}(T) = \Theta(\mu)(T).
\end{align*}
Consequently, $(\omega_{1,1}\triangleleft\mu_1)*(\omega_{1,1}\triangleleft\mu_2) = \omega_{1,1}\triangleleft(\mu_1*\mu_2)$, for every $\mu_1,\mu_2\in \Prob(\G)$.

The coaction of $\G$ on $B(\ell^2(\G))$ defined by
\begin{align*}
    \Delta^r(T) = V(T\otimes 1)V^*
\end{align*}
restricts to the adjoint action on $L^\infty(\hat\G^{op}) = L^\infty(\hat\G)'$. Since $\G$ is of Kac type, $h_{\hat\G^{op}}\circ\Theta(\mu)|_{L^\infty(\hat\G)'} = h_{\hat\G^{op}}$, that is, $\omega_{1,1}\triangleleft \mu$ is a regular $h$-hyperstate.

Let $a \in L^{\infty}(\hat{\G})$ and $x \in \ell^{\infty}(\G)$. We first observe that
\begin{align*}
    \iota(\mu)(ax)=\mu(E(ax))=\mu(h(a)x)=h(a)\mu(x).
\end{align*}
Since $\Theta(\mu)$ is $L^{\infty}(\hat{\G})$-bimodular and $y \Lambda_{h}(1)=\epsilon(y) \Lambda_{h}(1)$ for every $y\in \ell^{\infty}(\G)$, we have
\begin{align*}
    \omega_{1,1} \triangleleft \mu(ax)&=\omega_{1,1}(\Theta(\mu)(ax))=\omega_{1,1}(a ((\id \otimes \mu)\Delta(x))) \\&=\langle a(\id \otimes \mu) \Delta(x) \Lambda_{h}(1), \Lambda_{h}(1) \rangle =\langle (\id \otimes \mu) \Delta(x) \Lambda_{h}(1), a^{*}\Lambda_{h}(1) \rangle \\&=\langle \epsilon((\id \otimes \mu) \Delta(x)) \Lambda_{h}(1), \Lambda_{h}(a^{*}) \rangle = \langle \mu(x) \Lambda_{h}(1), \Lambda_{h}(a^{*}) \rangle \\&=h(a)\mu(x),
\end{align*}
where $\epsilon$ is the counit of $\G$. Since $L^{\infty}(\hat{\G})\ell^{\infty}(\G):=\textrm{span}\{ax : a \in L^{\infty}(\hat{\G}), \, x \in \ell^{\infty}(\G)\}$ is weak$^{*}$-dense in $B(\ell^2(\G))$, we conclude that $\iota(\mu)=\omega_{1,1} \triangleleft \mu$. Hence, $A_{\mu}=A_{\omega_{1,1} \triangleleft \mu}$. In particular, the Shannon entropy and the Avez entropy of $\mu$ coincide with those of $\omega_{1,1} \triangleleft \mu$.

\begin{prop}\label{Avez Entropy Equation}
    We have $H(\mu) = H(\omega_{1,1}\triangleleft \mu)$ and $h(\mu) = h(\omega_{1,1}\triangleleft \mu)$.
\end{prop}
\begin{proof}
    By the preceding discussion, $A_{\mu}=A_{\omega_{1,1} \triangleleft \mu}.$ Therefore, by the definition of the entropy, $H(\mu)=H(\omega_{1,1} \triangleleft \mu)$. Since $(\omega_{1,1}\triangleleft\mu_1)*(\omega_{1,1}\triangleleft\mu_2) = \omega_{1,1}\triangleleft(\mu_1*\mu_2)$ for every $\mu_1, \mu_2 \in \Prob(\G)$, it follows that $(\omega_{1,1}\triangleleft\mu)^{*n} = \omega_{1,1}\triangleleft(\mu^{*n})$, for every $n \geq 1$. Applying the above argument to $\mu^{*n}$, we obtain $H((\omega_{1,1}\triangleleft\mu)^{*n}) = H(\mu^{*n})$, for every $n \geq 1$. Hence, by the definition of the Avez entropy, $h(\omega_{1,1}\triangleleft\mu) = h(\mu)$.
\end{proof}

\subsection{Noncommutative Lyapunov Exponents}
Let $\G$ be a unimodular discrete quantum group. We say that $\mu\in \Prob(\G)$ has finite first log moment with respect to a (central) weight $w$ if $\mu(\log w) < \infty$.
\begin{defn}
    Let $w$ be a weight on $\G$, and let $\mu\in \Prob(\G)$ have finite first $\log w$-moment. The Lyapunov exponent of $\mu$ with respect to $w$ is defined by
    $$\Lc_w(\G,\mu) = \lim_{n\to\infty}\frac{1}{n}\mu^{*n}(\log w).$$
\end{defn}
When $\mu\in \Prob(\Irr(\hat\G))$, we identify $\mu$ with the corresponding element of $\Prob(\G)$ given by $\mu = \sum_{u\in \Irr(\hat\G)} \frac{\mu(u)}{n_u}\mathrm{tr}_u$. Moreover, $\mathrm{tr}_u*\mathrm{tr_v} = \sum_{w\subseteq u\otimes v}\mathrm{tr}_w$ and $n_u n_v = \sum_{w\subseteq u\otimes v}n_w$. For the sum $\sum_{w\subseteq u\otimes v}$, we are summing over all irreducibles in the decomposition of $u\otimes v$ into irreducibles (which necessarily counts all repetitions) and, inductively, we use the same notation for finite tensor products of irreducibles. Then
\begin{align*}
    \mu^{*n} &= \sum_{u_1,\ldots, u_n\in \Irr(\hat{\G})} \frac{\mu(u_1)\cdots \mu(u_n)}{n_{u_1}\cdots n_{u_n}}\mathrm{tr}_{u_1}*\cdots *\mathrm{tr}_{u_n}
    \\
    &= \sum_{u_1,\ldots, u_n\in \Irr(\hat{\G})}\sum_{z\subseteq u_1\otimes\cdots\otimes u_n}\frac{\mu(u_1)\cdots \mu(u_n)}{n_{u_1}\cdots n_{u_n}}\mathrm{tr}_z.
\end{align*}

\begin{lem}
    Let $w$ be a weight on $\G$, and let $\mu\in \Prob(\G)$ with finite first $\log w$-moment. Then $\Lc_w(\G,\mu)$ exists.
\end{lem}
\begin{proof}
    We first show that $\mu*\nu(\log w)\leq \mu(\log w)+\nu(\log w)$ for any two $\mu,\nu\in \Prob(\G)$ with finite first $\log w$-moments. Indeed,
    $$\mu*\nu(\log w) = (\mu\otimes\nu)\Delta(\log w) = (\mu\otimes\nu)\log(\Delta(w))\leq \mu(\log w)+\nu(\log w),$$
    where the inequality follows from the operator monotonicity of $\log$ and the defining property of the weight $w$.
    Therefore, the mapping $n\mapsto \mu^{*n}(\log(w))$ is subadditive. Hence, by Fekete's Lemma, the limit $\lim_{n\to\infty} \frac{1}{n}\mu^{*n}(\log(w)) = \Lc_w(\G,\mu)$ exists.
\end{proof}
The proof of the following is routine and so we leave it to the reader.
\begin{prop}
    Let $w$ be a weight on $\G$, and let $\mu\in \Prob(\G)$ with finite first $\log w$-moment. The following hold:
    \begin{enumerate}
        \item The Lyapunov exponent $\Lc_w(\G,\mu)$ is a nonnegative number.

        \item If $\tilde{w}$ is a weight equivalent to $w$, then $\Lc_{\tilde{w}}(\G,\mu) = \Lc_w(\G,\mu)$.
    \end{enumerate}
\end{prop}
\begin{thm}\label{Lyaponuv exponent vanishes}
    Let $\fL$ be a length function on $\Irr(\hat\G)$, and let $\mu\in \Prob(\Irr(\hat\G))$ with finite $\log(1 + \fL)$-moment. Then the Lyapunov exponent with respect to $1 + \fL$ vanishes, that is, 
    $$\Lc_{1 + \fL}(\G,\mu) = \lim_{n\to\infty} \frac{1}{n} \mu^{*n}(\log(1 + \fL)) = 0.$$
\end{thm}
\begin{proof}
    The proof follows from a similar argument as that of \cite[Theorem 3.7]{ADSW24}, with $G$ replaced by $\Irr(\hat\G)$ and the group products $s_1\cdots s_n$ replaced by tensor products $u_1\otimes\cdots \otimes u_n$, and where we note that $\log(1 +\fL)\in L^1(\Irr(\hat\G),\mu)$. Accordingly, let $\Psi$, $F$, $M > 0$ be as in the proof of \cite[Theorem 3.7]{ADSW24} (which are, more precisely, given by \cite[Theorem 3.6]{ADSW24} and the subsequent estimates). Then, define $\Theta : \Irr(\hat\G)\to [M,\infty)$ by $\Theta(u) = F(\fL(u)) + M$. We have that $\Theta$ is subadditive because if $z\subseteq u\otimes v$ then 
    \begin{align*}
        \Theta(z) = F(\fL(z)) + M\leq F(\fL(u) + \fL(v)) + M\leq F(\fL(u)) + F(\fL(v)) + 2M = \Theta(u)+\Theta(v).
    \end{align*}
    By an induction argument we then get that $\Theta(z)\leq \Theta(u_1)+\cdots + \Theta(u_n)$ when $z\subseteq u_1\otimes \cdots \otimes u_n$. Then
    \begin{align*}
        \sum_{u \in \Irr(\hat{\G})} \mu^{*n}(u)\Theta(u)&=\sum_{u_1,\ldots,u_n}\sum_{u \subseteq u_1\otimes \cdots \otimes u_n}\mu(u_1) \cdots \mu(u_n)\frac{n_u}{n_{u_1}\cdots n_{u_n}}\Theta(u) \\& \leq \sum_{u_1,\ldots,u_n}\sum_{u \subseteq u_1\otimes \cdots \otimes u_n} \mu(u_1) \cdots \mu(u_n)\frac{n_u}{n_{u_1}\cdots n_{u_n}} \bigl(\Theta(u_1)+ \cdots +\Theta(u_n) \bigr) \\&=\sum_{u_1,\ldots,u_n \in \Irr(\hat{\G})}\mu(u_1) \cdots \mu(u_n) \bigl(\Theta(u_1)+ \cdots +\Theta(u_n) \bigr)\\&=n\sum_{u \in \Irr(\hat{\G})} \mu(u)\Theta(u).
    \end{align*}
    Let $\epsilon>0$. Like in the proof of \cite[Theorem 3.7]{ADSW24}, there exists $C>0$ such that $\log(1+y) \leq \epsilon(F(y)+M) +C$ for all $y \geq 0$. Hence,
    \begin{align*}
        0 \leq \frac{1}{n}\sum_{u \in \Irr(\hat{\G})} \mu^{*n}(u) \log(1+\fL(u)) \leq \frac{\epsilon}{n} \sum_{u \in \Irr(\hat{\G})} \mu^{*n}(u)\Theta(u)+\frac{C}{n} \leq \epsilon \sum_{u \in \Irr(\hat{\G})} \mu(u)\Theta(u)+\frac{C}{n}.
    \end{align*}
    Taking $\limsup_{n \to \infty}$ and then using that $\epsilon>0$ is arbitrary, we complete the proof.
\end{proof}

\subsection{Furstenberg Entropy}

In this subsection, we realize the notion of Furstenberg entropy defined in \cite{DP22} in the setting of quantum group dynamics. Let $\G$ be a unimodular discrete quantum group. Let $(N, \alpha)$ be a $\G$-dynamical system, and let $\nu$ be a normal faithful state on $N$. We identify $N\subseteq B(L^2(N,\nu))$. Let $\mu \in \Prob(\G)$.

For simplicity, we write $\Omega=\tilde{\nu}$, where $\tilde{\nu}$ is the dual weight of $\nu$ given by $\tilde{\nu}=\nu \circ \alpha^{-1} \circ E_{\alpha}$ on $N \rtimes \G$. Since $\Omega$ is a normal faithful $h$-hyperstate, we obtain a $W^*$-inclusion $(L^\infty(\hat\G),h)\subseteq (N\rtimes\G,\Omega)$.

Consider the $h$-hyperstate $(\omega_{1,1}\triangleleft\mu)\otimes \nu$ on $B(\ell^2(\G)\otimes L^2(N,\nu))$. In this case,
\begin{align*}
    \fP_{(\omega_{1,1}\triangleleft\mu)\otimes \nu} = \Theta(\mu)\otimes\id,
\end{align*}
where $\Theta(\mu):B(\ell^2(\G)) \to B(\ell^2(\G))$ denotes the unique normal extension of $L_{\mu}$ satisfying
\begin{align*}
    \Delta^{r} \circ \Theta(\mu)=(\id \otimes L_{\mu}) \circ \Delta^{r}.
\end{align*}

Let $\fH_\mu$ be the Poisson boundary associated with $\mu\in\Prob(\G)$. We write $(\fB_{\omega_{1,1} \triangleleft \mu}, \zeta_{\omega_{1,1} \triangleleft \mu})$ for the Poisson boundary of $\omega_{1,1} \triangleleft \mu$, equipped with the stationary state $\zeta_{\omega_{1,1} \triangleleft \mu}$. By \cite[Theorem 2.4]{KNR14}, there is an equivariant isomorphism
\begin{align*}
    \fB_{\omega_{1,1} \triangleleft \mu} \to \fH_\mu\rtimes\G, \quad  ~ T\mapsto \Delta_{\fH_{\mu}}(T).
\end{align*}

We now introduce our definition of Furstenberg entropy for a $W^*$-coaction of a discrete quantum group. We will show that this notion coincides with the Furstenberg entropy arising from the $W^*$-inclusion $(L^\infty(\hat\G),h)\subseteq (N\rtimes\G,\Omega)$ discussed above.
\begin{defn}
    The Furstenberg entropy of $\nu$ is defined by 
    $$h_\mu(\nu) := -((\omega_{1,1}\triangleleft\mu)\otimes\nu)(\log(\nabla_\Omega)).$$
\end{defn}
\begin{prop}\label{Furstenberg Entropy Equation}
    We have that $h_\mu(\nu) = h_{\omega_{1,1}\triangleleft\mu}(N\rtimes\G, \Omega)$.
\end{prop}
\begin{proof}
    Note that the projection $e_{L^\infty(\hat\G)} : L^2(\hat\G)\otimes L^2(N,\nu)\to L^2(\hat\G)$ is given by $e_{L^\infty(\hat\G)} (\xi \otimes \eta) = \xi \langle \eta, \Lambda_{\nu}(1) \rangle$. So,
    $$e_{L^\infty(\hat\G)}\log(\nabla_\Omega)e_{L^\infty(\hat\G)} (\xi\otimes\Lambda_\nu(1)) = (\id\otimes \nu)((\log(\nabla_\Omega))\xi, \quad \xi \in L^2(\hat\G).$$
    Therefore,
    \begin{align*}
        h_{\omega_{1,1}\triangleleft \mu}(N\rtimes\G, \Omega) &= -(\omega_{1,1}\triangleleft\mu)(e_{L^\infty(\hat\G)}\log(\nabla_\Omega)e_{L^\infty(\hat\G)}) = -((\omega_{1,1}\triangleleft\mu)\otimes\nu)(\log(\nabla_\Omega)).
    \end{align*}
\end{proof}

To apply the noncommutative framework of Das and Peterson, we seek conditions ensuring that $\omega_{1,1} \triangleleft \mu \in S_{h}(B(L^2(\hat{\G})))$ is a normal regular strongly generating hyperstate. In particular, to determine conditions under which $\omega_{1,1} \triangleleft \mu$ is strongly generating, we first need to consider its standard form. Recall that $\G$ is a unimodular discrete quantum group.

For each $u \in \Irr(\hat \G)$, choose a unitary representative $v_{u} \in B(H_{u}) \otimes L^{\infty}(\hat \G)$. Write $n_{u}=\dim H_{u}$ and the matrix form $v_{u}=(v_{u,k,l})_{k,l}$ with respect to an orthonormal basis $\{e_{i}^{u} \}_{1 \leq i \leq n_u}$ of $H_{u}$. For each $\xi, \eta \in H_{u}$, write $\omega_{\xi, \eta}(T)=\langle T \xi, \eta \rangle$, for $T \in B(H_u)$. More generally, for a unitary corepresentation $v \in B(H) \otimes L^{\infty}(\hat{\G})$ and $\xi, \eta \in H$, write
\begin{align*}
    v_{\xi, \eta}=(\omega_{\xi, \eta} \otimes \id)(v) \in L^{\infty}(\hat{\G}).
\end{align*}
Recall that $\mu \in \Prob(\G)$ is nondegenerate if, for every nonzero positive element $x \in \ell^{\infty}(\G)$, there exists an integer $n \geq 1$ such that $\mu^{*n}(x)>0$. Note that if $\mu \in \Prob(\Irr(\hat{\G}))$, then $\mu$ is nondegenerate if and only if, for every $u \in \Irr(\hat{\G})$, there exists an integer $n \geq 1$ such that $\mu^{*n}(u)>0$. The following lemma shows that, under this assumption, $\omega_{1,1}\triangleleft\mu$ is strongly generating.

\begin{lem}\label{Technical Conditions Lemma}
    Let $\mu \in \Prob({\G})$ be nondegenerate. Then $\omega_{1,1}\triangleleft\mu$ is a normal regular and strongly generating $h$-hyperstate.
\end{lem}
\begin{proof}
    We only need to verify the strongly generating property. For each integer $n \geq 1$ and $u \in \Irr(\hat{\G})$, there exists a positive operator $D_{u}^{(n)}$ satisfying
    \begin{align*}
        \mu^{*n}(x)= \sum_{u} \mathrm{tr}_u(D_{u}^{(n)}x),
    \end{align*}
    for every $x \in \ell^{\infty}(\G)$. By the spectral decomposition, we may write
    \begin{align*}
        D_{u}^{(1)}=\sum_{i=1}^{n_u} \lambda_{i}^{u} |\xi_{i}^{u} \rangle \langle \xi_{i}^{u}|,
    \end{align*}
    where $\lambda_{i}^{u} \geq 0$ and $\{\xi_{i}^{u}\}_{i}$ forms an orthonormal basis of $H_u$. Let $\pi_u:\ell^{\infty}(\G) \to B(H_u)$ denote the canonical projection. Then
\begin{align*}
    (\omega_{1,1}\triangleleft\mu)(T)&=(\omega_{1,1}\otimes\mu)(V(T \otimes 1)V^{*})\\&=\sum_{u}\sum_{i}\lambda_i^{u}\langle(T \otimes 1)((\id \otimes \pi_u)(V))^{*}(\Lambda_h(1)\otimes\xi_i^u),((\id \otimes \pi_u)(V))^{*}(\Lambda_h(1)\otimes\xi_i^u)\rangle\\&=\sum_{u}\sum_{i,j}\lambda_i^u\left\langle T\Lambda_h\bigl((v_u)_{\xi_i^u,e_j^u}\bigr),\Lambda_h\bigl((v_u)_{\xi_i^u,e_j^u}\bigr)\right\rangle.
\end{align*}
By the orthogonality relations, this gives the standard form of $\omega_{1,1}\triangleleft\mu$.
By the description of the standard form, it suffices to show that the unital algebra $\mathcal{A}_{0}$ generated by $\{\bigl((v_{u})_{\xi_i^u,e_{j}^{u}}\bigr)^* :u \in \Irr(\hat{\G}), \, 1 \leq i, j \leq n_u, \, \lambda_{i}^{u}>0\}$ is weakly dense in $L^{\infty}(\hat{\G})$. Let $K_{u}^{(n)}$ be the range of $D_{u}^{(n)}$. Since $\mu$ is nondegenerate, for every $u \in \Irr(\hat{\G})$, it follows that $\textrm{span}\bigl\{K_{u}^{(n)} : n \geq 1 \bigr\}=H_{u}$.

   Fix $n \geq 1$ and $u \in \Irr(\hat{\G})$. Note that
   \begin{align*}
       D_u^{(n)}=\sum_{u_1,\ldots,u_n}\sum_{r}\left(V_{u_1, \ldots, u_n}^{u, r}\right)^{*}\bigl(D_{u_1}^{(1)} \otimes \cdots \otimes D_{u_n}^{(1)}\bigr)V_{u_1, \ldots, u_n}^{u, r},
   \end{align*}
   where the sum ranges over all $u_1, \ldots , u_n \in \Irr(\hat{\G})$ and all multiplicity indices $r$ for which $u$ occurs in $u_1 \otimes \cdots \otimes u_n$, and $V_{u_1, \ldots, u_n}^{u, r}:H_{u} \to H_{u_1} \otimes \cdots \otimes H_{u_n}$ are isometric intertwiners. This follows from the fact that for all $x \in B(H_u)_{+}$,
   \begin{align*}
       \mathrm{tr}_{u}(D_u^{(n)}x)&=\mu^{*n}(x)=(\mu \otimes \cdots \otimes \mu)\Delta^{(n-1)}(x)\\&=\sum_{u_1,\ldots,u_n}\mathrm{Tr}\bigl((D_{u_1}^{(1)}\otimes \cdots \otimes D_{u_n}^{(1)})(\pi_{u_1}\otimes \cdots \otimes \pi_{u_n})\Delta^{(n-1)}(x)\bigr)\\&=\sum_{u_1,\ldots,u_n}\sum_r\mathrm{Tr}\bigl((D_{u_1}^{(1)}\otimes \cdots \otimes D_{u_n}^{(1)})V_{u_1,\ldots,u_n}^{u,r}x(V_{u_1,\ldots,u_n}^{u,r})^{*}\bigr)\\&=\sum_{u_1,\ldots,u_n}\sum_r\mathrm{tr}_u\bigl((V_{u_1,\ldots,u_n}^{u,r})^{*}(D_{u_1}^{(1)}\otimes \cdots \otimes D_{u_n}^{(1)})V_{u_1,\ldots,u_n}^{u,r}x\bigr).
   \end{align*}
   Here, $\Delta^{(1)}=\Delta$, $\Delta^{(2)}=(\Delta \otimes \id)\Delta$, and so on. Consequently,
   \begin{align*}
       K_{u}^{(n)} \subset \operatorname{span} \Bigl\{ \left(V_{u_1, \ldots, u_n}^{u, r}\right)^{*}\bigl(K_{u_1}^{(1)} \otimes \cdots \otimes K_{u_n}^{(1)} \bigr) : u_1, \ldots, u_n \in \Irr(\hat{\G}), r \Bigr\}.
   \end{align*}
   Since $K_{u_i}^{(1)}$ is the range of $D_{u_i}^{(1)}$, we have $\bigl((v_{u_i})_{\xi_i,\eta_i}\bigr)^* \in \mathcal{A}_0$, for every $\xi_i \in K_{u_i}^{(1)}, \, \eta_i \in H_{u_i}$ and $i=1, \ldots, n$. Let $\eta \in H_{u}$, and write $V_{u_1, \ldots, u_n}^{u, r}\eta=\sum_{j=1}^{s} \eta_{1, j} \otimes \cdots \otimes \eta_{n, j}$. Then
   \begin{align*}
       \bigl((v_u)_{\left(V_{u_1, \ldots, u_n}^{u,r}\right)^{*}(\xi_{1} \otimes \cdots \otimes \xi_{n}),\eta}\bigr)^*=\sum_{j=1}^{s} \bigl((v_{u_n})_{\xi_n,\eta_{n,j}}\bigr)^* \cdots \bigl((v_{u_1})_{\xi_1,\eta_{1,j}}\bigr)^* \in \mathcal{A}_0,
   \end{align*}
   for every $\xi_i \in K_{u_i}^{(1)}$. Therefore, we obtain $\bigl((v_{u})_{\xi,\eta}\bigr)^* \in \mathcal{A}_{0}$ for every $\xi \in K_{u}^{(n)}, \eta \in H_{u}$, and $n \geq 1$. Since $\textrm{span}\bigl\{K_{u}^{(n)} : n \geq 1 \bigr\}=H_{u}$ and the Hopf $^*$-algebra of matrix coefficients is $*$-closed, this Hopf $^*$-algebra is contained in $\mathcal{A}_0$. As this Hopf $^*$-algebra is weakly dense in $L^{\infty}(\hat{\G})$, the algebra $\mathcal{A}_{0}$ is weakly dense in $L^{\infty}(\hat{\G})$.    \end{proof}

We next show that, for any $\mu \in \Prob(\G)$, the following two stationary conditions are equivalent.

\begin{prop}\label{Stationarity Proposition}
    The state $\nu$ is $\mu$-stationary if and only if $\Omega$ is $\omega_{1,1}\triangleleft\mu$-stationary. 
\end{prop}
\begin{proof}
    Write $\omega_{1,1} \triangleleft \mu(T)=\underset{n}{\sum} \langle T \Lambda_{h}(z_{n}^{*}), \Lambda_{h}(z_{n}^{*}) \rangle$ for the standard form of $\omega_{1,1} \triangleleft \mu$, where $\{z_{n}\}_{n} \subset L^{\infty}(\hat{\G})$ is an $h$-orthogonal sequence satisfying $\underset{n}{\sum} \, z_{n}^{*} z_{n}=1$. Let $x \in N$ and $a \in L^{\infty}(\hat{\G})$ be arbitrary. Then
    \begin{align*}
        ((\omega_{1,1} \triangleleft \mu) * \Omega)((a \otimes 1)\alpha(x))&=\omega_{1,1} \triangleleft \mu(\fP_{\Omega}((a \otimes 1)\alpha(x)))\\&=\omega_{1,1} \triangleleft \mu(e_{L^{\infty}(\hat{\G})} ((a \otimes 1) \alpha(x)) e_{L^{\infty}(\hat{\G})})\\&=\sum_{n} \langle e_{L^{\infty}(\hat{\G})}(a \otimes 1) \alpha(x) e_{L^{\infty}(\hat{\G})} \Lambda_{h}(z_{n}^{*}), \Lambda_{h}(z_{n}^{*}) \rangle_{h} \\&=\sum_{n} \langle (a \otimes 1) \alpha(x) (\Lambda_{h}(z_{n}^{*}) \otimes \Lambda_{\nu}(1)), \Lambda_{h}(z_{n}^{*}) \otimes \Lambda_{\nu}(1) \rangle_{h \otimes \nu}\\&=((\omega_{1,1} \triangleleft \mu) \otimes \nu)((a \otimes 1) \alpha(x))\\&=(\mu \otimes \nu)(\alpha(x)) \, h(a)=(\mu * \nu)(x) h(a).
    \end{align*}
    Also, we have $\Omega((a \otimes 1) \alpha(x))=\nu(x)h(a)$. Therefore, the result follows.
\end{proof}

By combining the fundamental results of \cite{DP22, Zho24b} with our work in this paper, we obtain the following entropy results in the setting of dynamical systems. We will use the following observation: If $\mu \in \Prob(\G)$ is nondegenerate, since the associated normal faithful state of $\fH_{\mu}$, $\zeta_{\mu}:=\mu|_{\fH_{\mu}}$, is $\mu$-stationary, it follows from Proposition~\ref{Stationarity Proposition}  that $\Omega_{\fH_{\mu}}:=\widetilde{\zeta_{\mu}}$ is $\omega_{1,1}\triangleleft\mu$-stationary.

\begin{thm}\label{Entropies and Dynamical Systems}
    Let $\mu\in \Prob(\G)$ be nondegenerate with finite entropy, and let $(N, \alpha)$ be a $\G$-dynamical system. Let $\nu$ be a normal faithful $\mu$-stationary state on $N$. The following hold:
    \begin{enumerate}
        \item $h_\mu(\nu)\leq h(\mu)$.
        \item $h_\mu(\zeta_{\mu}) = h(\mu)$.
        \item $h_\mu(\nu) = h(\mu)$ if and only if $(\fH_\mu\rtimes\G,\Omega_{\fH_\mu}) \cong (N\rtimes \G, \Omega)_{\mathrm{RN}}$.
        \item For any $\mu$-boundary $(\fB_0, \zeta_0)$, we have $h_\mu(\zeta_0) = h(\mu)$ if and only if $(\fB_0,\zeta_0) = (\fH_\mu, \zeta_{\mu})$.
        \item $\fH_\mu = \C1$ if and only if $h(\mu) = 0$.
    \end{enumerate}
\end{thm}
\begin{proof}
    By Lemma~\ref{Technical Conditions Lemma}, $\omega_{1,1}\triangleleft\mu$ is a normal regular strongly generating $h$-hyperstate.
    \begin{enumerate}
        \item Since $\nu$ is $\mu$-stationary, $\Omega$ is $\omega_{1,1}\triangleleft\mu$-stationary by Proposition~\ref{Stationarity Proposition}. Therefore, by the observations in the first paragraph above, we can apply \cite[Corollary 5.13]{DP22} to obtain $h_{\omega_{1,1}\triangleleft \mu}( N\rtimes\G, \Omega) \leq h(\omega_{1,1}\triangleleft\mu)$. Moreover, by Proposition~\ref{Furstenberg Entropy Equation}, $h_\mu(\nu) = h_{\omega_{1,1}\triangleleft\mu}(N\rtimes\G, \Omega)$, and by Proposition~\ref{Avez Entropy Equation}, $h(\mu) = h(\omega_{1,1}\triangleleft\mu)$. Hence, the claim holds.
        
        \item Recall that we have the identification $\fB_{\omega_{1,1}\triangleleft\mu}\cong \fH_\mu\rtimes\G$. By the observations in the first paragraph above, we can apply \cite[Theorem A]{Zho24b} to obtain $h_{\omega_{1,1}\triangleleft \mu}(\fH_\mu\rtimes\G, \Omega_{\fH_{\mu}}) = h(\omega_{1,1}\triangleleft\mu)$. The conclusion now follows by the same argument as in (1).

        \item By the same argument as in (1) and (2), $h_\mu(\nu) = h(\mu)$ is equivalent to $h_{\omega_{1,1}\triangleleft \mu}(N\rtimes\G, \Omega) = h(\omega_{1,1}\triangleleft\mu)$. By \cite[Corollary D]{Zho25}, the latter equality is equivalent to $(\fH_\mu\rtimes\G,\Omega_{\fH_\mu}) \cong (N\rtimes \G, \Omega)_{\mathrm{RN}}$.
        
        \item Let $(\fB_0, \zeta_0)$ be a $\mu$-boundary. Then the intermediate subalgebra
        $$L^\infty(\hat\G)\subseteq \fB_0\rtimes\G\subseteq \fH_\mu\rtimes\G \cong \fB_{\omega_{1,1}\triangleleft\mu}$$
        is a $\omega_{1,1}\triangleleft\mu$-boundary. By Proposition~\ref{Furstenberg Entropy Equation}, $h_\mu(\zeta_{0}) = h_{\omega_{1,1}\triangleleft\mu}(\fB_0\rtimes\G, \Omega)$. Hence, by \cite[Theorem A]{Zho24b}, $h_\mu(\zeta_0) = h(\omega_{1,1}\triangleleft\mu) = h(\mu)$ if and only if $\fB_0\rtimes\G = \fH_\mu\rtimes \G$. Finally, by standard techniques (see also Lemma \ref{isomorphic crossed product implies isomorphic vNA} for a more general statement), $\fB_0\rtimes\G = \fH_\mu\rtimes \G$ if and only if $\fB_0 = \fH_\mu$.
        
        \item  By combining the above observations with \cite[Theorem A]{Zho24b}, we conclude that $h(\mu) = 0$ if and only if $(\fH_\mu\rtimes\G, \Omega_{\fH_{\mu}}) \cong (L^\infty(\hat\G), h)$ if and only if $\fH_\mu = \C1$.
    \end{enumerate}
\end{proof}

\section{Representation Theory and Koopman representation}

Recall that if a discrete group $G$ acts on a standard probability space $(X, \xi)$, then one can consider the ($L^2$-)Koopman representation $\pi_{2,X}: G \to B(L^2(X, \xi))$ defined by
\begin{align*}
    [\pi_{2,X}(s)f](x)=\left[ \frac{d(s \xi)}{d \xi}(x) \right]^{\frac{1}{2}}f(s^{-1}x),
\end{align*}
for all $s \in G$, $f \in L^2(X, \xi)$, and a.e. $x \in X$. Recently, the Koopman representation of an action of a discrete group $G$ on a von Neumann algebra $\fA$ with respect to a normal faithful tracial state $\zeta$ on $\fA$ was introduced in \cite{Jan26}, using the theory of noncommutative $L_{p}$-spaces. In this section, we introduce the Koopman representation of a unimodular discrete quantum group action.

Let $\G$ be a unimodular discrete quantum group. Let $(N, \alpha)$ be a $\G$-dynamical system, and let $\nu$ be a normal faithful state on $N$. For simplicity, we will again write $\Omega=\tilde{\nu}$, which is a normal faithful hyperstate on $N \rtimes \G$. Let $U$ be the unitary implementation of $\alpha$.

Motivated by the fact that the classical Koopman representation is related to the modular operator, as observed in \cite[Example 5.3]{DP22}, we are naturally led to consider the following candidate for the Koopman representation of $\G$ on $(N, \alpha)$ with respect to $\nu$:
\begin{align*}
    \pi : \ell^{1}(\G) \to B(L^{2}(N, \nu))
\end{align*}
given by
\begin{align*}
    \pi(f)(\Lambda_{\nu}(x))=(f \otimes \id)(\alpha(x) \nabla_{\Omega}^{\frac{1}{2}}) \Lambda_{\nu}(1),
\end{align*}
for all $f \in \ell^{1}(\G)$ and $x \in N$, where $\Lambda_{\nu} : N \to B(L^{2}(N, \nu))$ is the natural GNS inclusion, and $\nabla_{\Omega}$ is the modular operator of $(N \rtimes \G, \Omega)$. Alternatively, in order to obtain a $*$-homomorphism, we are naturally led to consider the map $\pi' : \ell^{1}(\G) \to B(L^{2}(N, \nu))$ given by $\pi'(f)=\pi(f \circ S)$, for all $f \in \ell^{1}(\G)$, where $S$ is the antipode of $\G$. It is not easy to check directly that the map $\pi$ is well-defined, let alone that it is an anti-$*$-homomorphism.

We begin by first considering the map $\rho : \ell^{1}(\G) \to B(L^{2}(N, \nu))$ given by $\rho(f)=(f \otimes \id)(U)$, for all $f \in \ell^{1}(\G)$. Using the fact that $U^*$ is a unitary corepresentation of $\G$, it is easy to check that the map $\rho$ is a well-defined anti-$*$-homomorphism.
\begin{lem}
    The map  $\rho : \ell^{1}(\G) \to B(L^{2}(N, \nu))$ is an anti-$*$-homomorphism.
\end{lem}

The next proposition shows that $\pi=\rho$. In particular, it follows that $\pi$ is a well-defined anti-$*$-homomorphism.

\begin{prop}\label{pi=rho}
    We have $\pi=\rho$. In particular, $\pi$ is a well-defined anti-$*$-homomorphism.
\end{prop}
\begin{proof}
    View $\ell^{\infty}(\G)$ as acting on $L^{2}(\hat\G)$. Let $f \in \ell^{1}(\G)$ be of the form $f(x)=\langle x \Lambda_{h}(a), \Lambda_{h}(a) \rangle_{h}$, for some $a \in L^{\infty}(\hat{\G})$. We only need to show that $\pi(f)\Lambda_{\nu}(x)=\rho(f)\Lambda_{\nu}(x)$ for every $x \in N$. Let $y \in N$ be arbitrary. Then we have
    \begin{align*}
    \langle \pi(f)\Lambda_{\nu}(x), \Lambda_{\nu}(y) \rangle_{\nu}&=\langle \alpha(x) \nabla_{\Omega}^{\frac{1}{2}}(\Lambda_{h}(a) \otimes \Lambda_{\nu}(1)), \Lambda_{h}(a) \otimes \Lambda_{\nu}(y) \rangle_{h \otimes \nu} \\&=\langle U(1 \otimes x)(\hat{J} \otimes J_{\nu}) J_{\Omega} \nabla_{\Omega}^{\frac{1}{2}} (\Lambda_{h}(a) \otimes \Lambda_{\nu}(1)), \Lambda_{h}(a) \otimes \Lambda_{\nu}(y) \rangle_{h \otimes \nu} \\&=\langle U(1 \otimes x)(\hat{J} \otimes J_{\nu}) S_{\Omega} (\Lambda_{h}(a) \otimes \Lambda_{\nu}(1)), \Lambda_{h}(a) \otimes \Lambda_{\nu}(y) \rangle_{h \otimes \nu} \\&=\langle U(1 \otimes x)(\hat{J} \otimes J_{\nu}) (\Lambda_{h}(a^{*}) \otimes \Lambda_{\nu}(1)), \Lambda_{h}(a) \otimes \Lambda_{\nu}(y) \rangle_{h \otimes \nu} \\&=\langle U (\Lambda_{h}(a) \otimes \Lambda_{\nu}(x)), \Lambda_{h}(a) \otimes \Lambda_{\nu}(y) \rangle_{h \otimes \nu}.
    \end{align*}
    On the other hand,
    $$\langle \rho(f) \Lambda_{\nu}(x), \Lambda_{\nu}(y) \rangle _{\nu} = \langle U(\Lambda_{h}(a) \otimes \Lambda_{\nu}(x)), \Lambda_{h}(a) \otimes \Lambda_{\nu}(y) \rangle _{h \otimes \nu}.$$
    Therefore, $\langle \pi(f) \Lambda_{\nu}(x), \Lambda_{\nu}(y) \rangle_{\nu}=\langle \rho(f) \Lambda_{\nu}(x), \Lambda_{\nu}(y) \rangle_{\nu}$, which completes the proof.
\end{proof}

To obtain a $*$-homomorphism, we make the following definition.

\begin{defn}
    The Koopman representation of $\G$ on $(N, \alpha)$ with respect to $\nu$ is the unital $*$-homomorphism $\pi_{N}: \ell^{1}(\G) \to B(L^2(N, \nu))$ defined by
    $$\pi_{N}(f)(\Lambda_{\nu}(x))=(f \circ S \otimes \id)(\alpha(x) \nabla_{\Omega}^{\frac{1}{2}}) \Lambda_{\nu}(1),$$
    for all $f \in \ell^{1}(\G)$ and $x \in N$. Here, $S$ is the antipode of $\G$. Equivalently, $\pi_{N}(f)=(f \circ S \otimes \id)(U)=(f \otimes \id)(U^{*})$.
\end{defn}
Strongly amenable actions were introduced and studied in \cite{DCDR24, DCDR25}. It was shown there that, for a discrete quantum group action on a $\sigma$-finite von Neumann algebra, strong amenability and amenability coincide. We begin by recalling the notions of equivariant correspondences and related concepts from \cite{DCDR24, DCDR25}. Note that we are using different duality conventions from the ones in \cite{DCDR24, DCDR25}, which results in minor technical differences. For the moment, let $\G$ be a locally compact quantum group. Given a unitary corepresentation $U\in L^\infty(\G)\otimes B(H)$ of $\G$ satisfying $(\Delta \otimes \id)(U)=U_{13}U_{23}$, we let $\pi_U : L^1(\G)\to B(H)$, $\pi_U(f) = (f\otimes\id)(U)$, denote the corresponding unital $*$-representation. Let $(N, \alpha_{N})$ and $(M, \alpha_{M})$ be $\G$-dynamical systems. A $\G$-$N$-$M$-correspondence is a quadruple ${~}_NH_M = (H,\pi, \rho, U_H)$ where
\begin{itemize}
    \item $H$ is a Hilbert space;
    \item $\pi : N\to B(H)$ is a normal unital $*$-representation;
    \item $\rho : M\to B(H)$ is a normal unital $*$-anti-representation;
    \item $U_H\in L^\infty(\G)\otimes B(H)$ is a unitary corepresentation of $\G$;
    \item the following relations hold: $\pi(a)\rho(b) = \rho(b)\pi(a)$, $U_H^*(1\otimes \pi(a))U_H = (\id\otimes \pi)(\alpha_N(a))$, and $U_H(1\otimes\rho(b))U_H^* = (R\otimes\rho)(\alpha_M(b))$, for all $a\in N$ and $b\in M$. Here, $R$ is the unitary antipode of $\G$.
\end{itemize}
We let $\mathrm{Corr}^\G(N,M)$ denote the $W^*$-category of $\G$-$N$-$M$-correspondences. When no confusion is likely to arise, we omit the subscripts $N$ and $M$. We define the unital $C^*$-algebra $C^\G(N,M)$ to be the separation-completion of $N_s\otimes L^1(\G)\otimes M_s$, where $N_s = \overline{\mathrm{Span}}\{ (f\otimes\id)\alpha_{N}(a) : a\in N, \, f\in L^1(\G)\}$, with respect to the semi-norm
$$\Bigl\Vert\sum^n_{i=1}a_i\otimes f_i\otimes b_i\Bigr\Vert = \sup_{H\in \mathrm{Corr}^\G(N,M)}\biggl\{ \Bigl\Vert\sum_{i=1}^n \pi(a_i)\pi_{U_H}(f_i)\rho(b_i)\Bigr\Vert\biggr \}.$$
Given $H\in \mathrm{Corr}^\G(N,M)$, we define the unital $*$-representation
$$\theta_H : C^\G(N,M)\to B(H), \quad \theta_H(a\otimes f\otimes b) = \pi(a)\pi_{U_H}(f)\rho(b),$$
for all $ a\in N_{s}, \,  f\in L^1(\G)$, and $ b\in M_{s}.$ Given $H,G\in \mathrm{Corr}^\G(N,M)$, we say that $H$ is weakly contained in $G$, and write $H\prec G$, if $\lVert \theta_H(x) \rVert \leq \lVert \theta_G(x) \rVert$ for all $x\in C^\G(N,M)$. Equivalently, for any $\epsilon>0$ and finite subsets $F_N, F_M, F_{\G}$ and $F_H=\{{\xi^{(1)}, \ldots , \xi^{(n)}}\}$ in $N, M, L^{1}(\G)$ and $H$, respectively, there exist sequences $\{ \xi^{(1)}_{k} \}_{k}, \ldots ,\{ \xi^{(n)}_{k} \}_{k}$ in $G$ with
\begin{align*}
    \sqrt{\underset{k}{\sum} \lVert \xi^{(1)}_{k}\rVert^{2}} \leq \lVert \xi^{(1)}\rVert,\ldots,\sqrt{\underset{k}{\sum} \lVert \xi^{(n)}_{k} \rVert ^{2}} \leq \lVert \xi^{(n)}\rVert,
\end{align*}
such that, for all $a \in F_N, \, b \in F_M, \, \omega \in F_{\G}$, and $1 \leq i,j \leq n$,
\begin{align*}
    \Bigl| \bigl\langle \pi_H(a) \pi_{U_H}(\omega) \rho_{H}(b) \xi^{(i)}, \xi^{(j)} \rangle - \sum_{k} \langle \pi_G(a) \pi_{U_G}(\omega) \rho_{G}(b) \xi^{(i)}_{k}, \xi^{(j)}_{k} \bigr\rangle \Bigr| < \epsilon.
\end{align*}

We have the trivial $\G$-$N$-$N$-correspondence, defined by
\begin{align*}
    L^2(N) = (L^2(N), \pi, \rho, U),
\end{align*}
where $N\subseteq B(L^2(N))$ is the standard representation of $N$, $U^{*}$ is the canonical implementation of $\alpha_N$, $\pi$ is the GNS representation of $N$, and $\rho$ is the conjugation representation of $N$.

For the crossed product $N\rtimes \G$, we have
\begin{align*}
    L^2(N\rtimes\G) = L^2(\G)\otimes L^2(N), \quad \pi_{L^2(N\rtimes\G)} = (\pi_{l}\otimes\pi_{L^2(N)})\circ\alpha_N,\quad \rho_{L^2(N\rtimes\G)} = (\pi_{r}\otimes \rho_{L^2(N)})\circ\alpha_N,
\end{align*}
and $U = W_{12}\otimes 1\in B(L^2(\G)\otimes L^2(\G)\otimes L^2(N))$. Finally, given an equivariant unital normal $*$-homomorphism $\pi : N\to M$ and $G\in \mathrm{Corr}^\G(M,M)$, we define ${~}_{\pi(N)} G_{\pi(N)} = (G, \pi_G\circ\pi, \rho_G\circ\pi, U_G)\in \mathrm{Corr}^\G(N,N)$.
\begin{defn}
\begin{itemize}
    \item Let $\G\curvearrowright N, M$, and let $\pi : N\to M$ be an equivariant unital normal $*$-homomorphism. We say that $\pi$ is $\G$-strongly amenable if
    $${~}_NL^2(N)_N\prec {~}_{\pi(N)}L^2(M)_{\pi(N)}.$$

    \item We say that $\G$ acts strongly amenably on $N$ if $\alpha_{N} : N\to N\rtimes\G$ is $\G$-strongly amenable.
\end{itemize}
\end{defn}

By \cite[Theorem 3.7]{DCDR25}, if $\G$ is a discrete quantum group and $(N, \alpha)$ is a $\sigma$-finite $\G$-dynamical system, then $\alpha$ is amenable if and only if it is strongly amenable.

For the rest of this section, we again assume that $\G$ is a unimodular discrete quantum group. Now, we show that, as in the classical case, if $\alpha:\G \curvearrowright N$ is an amenable action, then the Koopman representation is weakly contained in the left regular representation $\lambda_{\G}$ of $\G$. Recall that $\lambda_{\G}(f)=(f \otimes \id)W$, for all $f \in \ell^{1}(\G)$, where $W$ is the left fundamental unitary of $\G$.
We replace $L^2(N)$ with $L^2(N,\nu)$, and $L^2(N\rtimes\G)$ with $L^2(N\rtimes\G,\Omega)$, and we identify $N\subseteq B(L^2(N,\nu))$ and $N\rtimes\G\subseteq B(L^2(N\rtimes\G, \Omega))$. By \cite[Theorem 3.7]{DCDR25}, $\G$ acts amenably on $N$ if and only if ${~}_N L^2(N,\nu)_N\prec {~}_{\alpha(N)}L^2(N\rtimes\G,\Omega)_{\alpha(N)}$. Recall that, given unital $*$-representations $\pi : \ell^1(\G)\to B(H)$ and $\sigma : \ell^1(\G)\to B(K)$, we say that $\pi$ is weakly contained in $\sigma$, and write $\pi\prec \sigma$, if $\lVert \pi(f) \rVert \leq \lVert \sigma(f) \rVert$, for all $f\in \ell^1(\G)$.

\begin{prop}\label{amenability implies weak containment}
    If $\alpha:\G \curvearrowright N$ is an amenable action, then $\pi_{N}\prec \lambda_{\G}$.
\end{prop}
\begin{proof}
    By the preceding discussion, it suffices to prove that strong amenability implies $\pi_{N}\prec \lambda_{\G}$. Observe that for $f\in \ell^1(\G)$, $\theta_{L^2(N,\nu)}(1\otimes f \otimes 1) = \pi_{N}(f)$, and
    $$\theta_{L^2(N\rtimes\G,\Omega)}(1\otimes f\otimes 1) = (f\otimes\id\otimes\id)(W\otimes 1) = \lambda_{\G}(f)\otimes 1.$$
    Since $\G$ acts amenably on $N$, it also acts strongly amenably on $N$, and hence $\theta_{L^2(N\rtimes\G,\Omega)}\prec \theta_{L^2(N,\nu)}$. In particular, $\lVert \pi_{N}(f) \rVert \leq \lVert \lambda_{\G}(f) \rVert$, for all $f\in \ell^1(\G)$.
\end{proof}

\section{Maximal Furstenberg entropy}

We want to show that if a unimodular discrete quantum group has property RD and the Koopman representation is weakly contained in the left regular representation, then the Furstenberg entropy is maximal. In particular, this will imply that amenability of the action implies maximality of the Furstenberg entropy. For the classical case, this kind of argument is well developed (see \cite{ADSW24}). Recently, in \cite{Jan26} the case of an action of a discrete group on a von Neumann algebra was considered. We now consider the case of an action of a unimodular discrete quantum group on a von Neumann algebra.

\subsection{Weak containment of the Koopman representation in the left regular representation implies maximality of the Furstenberg entropy}

Let $\G$ be a unimodular discrete quantum group. Let $\mu\in \Prob(\Irr(\hat\G))$ with finite entropy. Like before, let $(N, \alpha)$ be a $\G$-dynamical system, and let $\nu$ be a normal faithful state on $N$. For simplicity, we will again write $\Omega=\tilde{\nu}$, which is a normal faithful hyperstate on $N \rtimes \G$. We also let $U$ be the unitary implementation of $\alpha$. We will show that, as in the case of an action of a discrete group on a von Neumann algebra (\cite{Jan26}), if $(\G, \mathcal{L})$ has property RD, $\mu$ has finite $\log (1+\mathcal{L})$-moment, and $\nu$ is $\mu$-stationary, then the Furstenberg entropy is maximal, that is, $h_\mu(\nu)=h(\nu)$. We first derive a formula for the Furstenberg entropy.

We recall some notation. For each $u \in \Irr(\hat \G)$, choose a unitary representative $v_{u} \in B(H_{u}) \otimes L^{\infty}(\hat \G)$. Let $n_{u}=\dim H_{u}$ and write $v_{u}=(v_{u,k,l})_{k,l}$ in matrix form. Let $\eta_{u,k,l}=n_{u} ^{\frac{1}{2}}\Lambda_{h}(v_{u,k,l}) \in L^{2}(\hat \G)$. By the orthogonality relations, $\{\eta_{u,k,l}\}_{u,k,l}$ forms an orthonormal basis of $L^{2}(\hat \G)$. Then we can canonically identify $\ell^\infty(\G)\cong \bigoplus^{\ell^\infty}_{u\in \Irr(\hat\G)} B(H_u)$ (see \cite[Chapter 7]{DR21}). Then the standard form of  $\omega_{1,1}\triangleleft\mu$ is given by
$$\omega_{1,1}\triangleleft\mu(T)=\sum_{u,k,l} \left\langle T \Lambda_{h} \left(\sqrt{\frac{\mu(u)}{n_{u}}} v_{u,k,l} \right), \Lambda_{h}\left(\sqrt{\frac{\mu(u)}{n_{u}}}v_{u,k,l} \right) \right\rangle_{h}.$$
So $\omega_{1,1}\triangleleft\mu$  is automatically regular, and it is strongly generating if $\mu$ is nondegenerate. For each $u \in \Irr(\hat{\G})$, let $f_{u} \in \ell^{1}(\G)$ be the state defined by $f_{u}(x)=\frac{\psi(xp_{u})}{\psi(p_{u})}=\frac{\psi(xp_{u})}{n_{u}^{2}}$, for all $x \in \ell^{\infty}(\G)$, where $p_{u}$ is the minimal central projection associated to $u\in \Irr(\hat\G)$. Then $f_{u}(x)=\frac{1}{n_{u}^{2}} \sum_{k,l} \langle x \eta_{u,k,l}, \eta_{u,k,l} \rangle_{h}$, for all $x \in \ell^{\infty}(\G)$. We can now derive a formula for the Furstenberg entropy that is useful for computations.

\begin{prop}\label{formula of Furstenberg entropy of the crossed product}
The Furstenberg entropy is given by
\begin{align*}
        h_{\mu}(\nu)&=-\sum_{u \in \Irr(\hat{\G})}\frac{\mu(u)}{n_{u}^{2}}\sum_{k,l=1}^{n_{u}}\langle \log \nabla_{\Omega}(\eta_{u,k,l} \otimes \Lambda_{\nu}(1)), \eta_{u,k,l} \otimes \Lambda_{\nu}(1) \rangle_{h \otimes \nu} \\&=-\sum_{u \in \Irr(\hat{\G})}\mu(u) \langle (f_{u} \otimes \id)(\log \nabla_{\Omega}) \Lambda_{\nu}(1), \Lambda_{\nu}(1) \rangle_{\nu}.
        \end{align*}
\end{prop}
\begin{proof}
    Recall that $h_{\mu}(\nu)=h_{\omega_{1,1}\triangleleft\mu}(N \rtimes \G, \Omega)$. Hence, by \cite[Lemma 5.4]{DP22},
    \begin{align*}
        h_{\mu}(\nu)&=-\sum_{u,k,l} \left\langle \log \nabla_{\Omega} \left(\sqrt{\frac{\mu(u)}{n_{u}}}(\Lambda_{h}(v_{u,k,l}) \otimes \Lambda_{\nu}(1)) \right), \sqrt{\frac{\mu(u)}{n_{u}}}(\Lambda_{h}(v_{u,k,l}) \otimes \Lambda_{\nu}(1) )\right\rangle_{h \otimes \nu} \\&=-\sum_{u}\frac{\mu(u)}{n_{u}^{2}} \sum_{k,l} \langle \log \nabla_{\Omega}(\eta_{u,k,l} \otimes \Lambda_{\nu}(1)), \eta_{u,k,l} \otimes \Lambda_{\nu}(1) \rangle_{h \otimes \nu}.
    \end{align*}
    Since $f_{u}(x)=\frac{1}{n_{u}^{2}} \sum_{k,l} \langle x \eta_{u,k,l}, \eta_{u,k,l} \rangle_{h}$, we have
    \begin{align*}
        \langle (f_{u} \otimes \id)(\log \nabla_{\Omega})\Lambda_{\nu}(1), \Lambda_{\nu}(1) \rangle_{\nu}=\frac{1}{n_{u}^{2}}\sum_{k,l} \langle \log \nabla_{\Omega}(\eta_{u,k,l} \otimes \Lambda_{\nu}(1)), \eta_{u,k,l} \otimes \Lambda_{\nu}(1) \rangle_{h \otimes \nu}.
    \end{align*}
    This completes the proof.
\end{proof}
Now, using arguments similar to those in \cite[Theorem 5.2]{ADSW24}, we will prove that for a unimodular discrete quantum group with property RD, weak containment of the Koopman representation in the left regular representation implies maximality of the Furstenberg entropy. We begin by estimating the entropy of the $n$-th convolution of $\omega_{1,1}\triangleleft\mu$. Recall that $(\omega_{1,1} \triangleleft \mu)^{*n}=\omega_{1,1} \triangleleft \mu^{*n}$. Note that, by Proposition \ref{pi=rho}, we have
\begin{align*}
     \langle (f_{u} \otimes \id)(U)\Lambda_{\nu}(1), \Lambda_{\nu}(1) \rangle_{\nu}&=\langle \rho(f_{u})\Lambda_{\nu}(1), \Lambda_{\nu}(1) \rangle_{\nu}=\langle \pi(f_{u})\Lambda_{\nu}(1), \Lambda_{\nu}(1) \rangle_{\nu}\\&=\langle (f_{u} \otimes \id)(\nabla_{\Omega}^{\frac{1}{2}})\Lambda_{\nu}(1), \Lambda_{\nu}(1) \rangle_{\nu}\\&=\frac{1}{n_{u}^{2}}\sum_{k,l=1}^{n_{u}} \langle \nabla_{\Omega}^{\frac{1}{2}}(\eta_{u,k,l} \otimes \Lambda_{\nu}(1)), \eta_{u,k,l} \otimes \Lambda_{\nu}(1) \rangle_{h \otimes \nu}\\&=\frac{1}{n_{u}^{2}}\sum_{k,l=1}^{n_{u}} \bigl\Vert \nabla_{\Omega}^{\frac{1}{4}}(\eta_{u,k,l} \otimes \Lambda_{\nu}(1)) \bigr\Vert_{h \otimes \nu}^{2}>0,
\end{align*}
since $\nabla_{\Omega}$ is invertible.

\begin{lem}\label{bound of entropy of nth convolution power}
    Suppose that $(\G, \fL)$ has property RD and $\pi_{N}\prec \lambda_{\G}$. Then there exist constants $k, D>0$ such that, for every $n \geq 1$,
$$H(\mu^{*n}) \leq \sum_{u \in \Irr(\hat{\G})} \mu^{*n}(u) \log \frac{(1+\fL(u))^{2k}}{\langle (f_{u} \otimes \id)(U) \Lambda_{\nu}(1), \Lambda_{\nu}(1)\rangle_{\nu}^{2}}+D.$$
\end{lem}
\begin{proof}
    Since $\pi_{N}\prec \lambda_{\G}$, we have that for every $\epsilon>0$ and every finite collection $f_{1},\ldots, f_{m} \in \ell^1(\G)$, there exists a family $\{\eta_{i}\}_{i} \subset \ell^2(\G)$ such that $\sum_{i} \lVert \eta_{i} \rVert _{2}^{2} \leq 1$, and, for each $j=1,\ldots, m$,
$$\Bigl|\langle (f_{j} \otimes \id)(U)\Lambda_{\nu}(1), \Lambda_{\nu}(1)\rangle_{\nu}-\sum_{i}\langle (f_{j} \otimes \id)(W^{*})\eta_{i}, \eta_{i} \rangle  \Bigr|<\epsilon.$$
    As in \cite[Theorem 5.2]{ADSW24}, using the equivalent characterization of property RD given in \cite[Proposition 4.1, RD(6)]{Cha17} together with the above approximation, we will derive an upper bound for the entropy of the $n$-th convolution power.
    We first show that there exists $k>0$ such that
$$\sum_{u \in \Irr(\hat{\G})}\frac{\langle (f_{u} \otimes \id)(U)\Lambda_{\nu}(1), \Lambda_{\nu}(1)\rangle_{\nu}}{(1+\mathcal{L}(u))^{k}}p_{u} \in \ell^{2}(\G).$$
To show this, for simplicity we temporarily assume that $\mathcal{L}(u) \in \mathbb{N} \cup {\{0\}}$ for every $u \in \Irr(\hat{\G})$ and that each $S_n=\{u : \mathcal{L}(u)=n\}$ is finite (the general case follows by a standard approximation argument). Fix $n \in \mathbb{N} \cup {\{0\}}$.  Then, by the above approximation, there exists a family $\{\eta_{i}\}_{i} \subset \ell^{2}(\G)$ such that $\sum_{i} \lVert \eta_{i} \rVert _{2}^{2} \leq 1$, and
$$\Bigl|\langle (f_{u} \otimes \id)(U)\Lambda_{\nu}(1), \Lambda_{\nu}(1) \rangle_{\nu}-\sum_{i}\langle (f_{u} \otimes \id)(W^{*})\eta_{i}, \eta_{i} \rangle  \Bigr|<\frac{1}{2^{n}|S_n|M_n},$$
for every $u \in S_{n}$, where $M_n=\underset{u \in S_n}{\operatorname{max}} \, n_u$. Let $c_{n, u}= \sum_{i} \langle (f_{u} \otimes \id)(W^{*})\eta_{i}, \eta_{i} \rangle$. Since $(\G, \mathcal{L})$ has property RD, the Fourier transform given by
$$\F(a)=(\psi \otimes \id)(W^{*}(a \otimes 1)), \quad a \in \bigoplus^{alg}_{u\in \Irr(\hat\G)} B(H_u)$$
satisfies the following estimate: there exist constants $C, d>0$ such that
$$\lVert \F(a) \rVert \leq C \lVert (1+\mathcal{L})^{d}a \rVert _{2}=C\sqrt{\sum_{u \in \Irr(\hat{\G})} (1+\mathcal{L}(u))^{2d}n_u \mathrm{tr} _{u}(a^{*}ap_{u})},$$
for every $a \in \bigoplus^{alg}_{u\in \Irr(\hat\G)} B(H_u)$. Let $k=d+1$. Now, let $a_n= \sum_{u \in S_{n}} \frac{\overline{c_{n, u}}}{(1+n)^{2k}}p_{u}$. By the definition of $a_n$ and the fact that $\mathcal{L}(u)=n$ for $u \in S_n$, we have
\begin{align*}
    \sum_{u \in S_{n}} \frac{|c_{n, u}|^{2}}{(1+\mathcal{L}(u))^{2k}}n_{u}^{2} &=\sum_{i} \langle \F(a_n)\eta_{i}, \eta_{i} \rangle  \leq \sum_{i} \lVert\F(a_n)\rVert \, \lVert\eta_{i}\rVert_{2}^{2} \\& \leq C \sqrt{\sum_{u \in S_{n}}(1+\mathcal{L}(u))^{2d}n_{u} \mathrm{tr}_{u}(a_{n}^{*}a_{n}p_{u})} \\&=\frac{C}{1+n}\sqrt{\sum_{u \in S_n}\frac{|c_{n, u}|^{2}}{(1+\mathcal{L}(u))^{2k}}n_{u}^{2}}. 
\end{align*}
Therefore,
$$\sum_{u \in S_{n}} \frac{|c_{n, u}|^{2}}{(1+\mathcal{L}(u))^{2k}}n_{u}^{2} \leq \frac{C^2}{(1+n)^{2}},$$
and thus
$$\sum_{u \in \Irr(\hat{\G})} \frac{|c_{n, u}|^{2}}{(1+\mathcal{L}(u))^{2k}}n_{u}^{2} \leq \sum _{n} \frac{C^2}{(1+n)^2}<\infty.$$
Using the above approximation, we conclude that
$$\sum_{u \in \Irr(\hat{\G})}\frac{\langle (f_{u} \otimes \id)(U)\Lambda_{\nu}(1), \Lambda_{\nu}(1)\rangle_{\nu}}{(1+\mathcal{L}(u))^{k}}p_{u} \in \ell^{2}(\G).$$
Using this, we will deduce the desired estimate. Let $\sigma_{0}$ be the function on $\Irr(\hat{\G})$ defined by
$$\sigma_{0}(u)=\frac{(1+\mathcal{L}(u))^{k}}{n_{u}\langle (f_{u} \otimes \id)(U)\Lambda_{\nu}(1), \Lambda_{\nu}(1)\rangle_{\nu}}.$$
Then $\sigma_{0}^{-2} \in \ell^{1}(\Irr(\hat{\G})).$ By Jensen's inequality,
$$\sum_{u \in \Irr(\hat{\G})} \mu^{*n}(u) \log\biggl( \frac{\sigma_{0}^{-2}(u)}{\mu^{*n}(u) \lVert \sigma_{0}^{-2} \rVert _{1}} \biggr) \leq 0,$$
and thus
\begin{align*}
    H(\mu^{*n})&=-\sum_{u \in \Irr(\hat{\G})}\mu^{*n}(u) \log \Bigl(\frac{\mu^{*n}(u)}{n_{u}^{2}} \Bigr)\\& \leq \sum_{u \in \Irr(\hat{\G})}\mu^{*n}(u) \log \frac{(1+\fL(u))^{2k}}{\langle (f_{u} \otimes \id)(U)\Lambda_{\nu}(1), \Lambda_{\nu}(1) \rangle_{\nu}^{2}}+\log \lVert\sigma_{0}^{-2}\rVert_{1}.
\end{align*}
\end{proof}
Using the above estimate, we now compute the asymptotic entropy.
\begin{thm}\label{weak containment Implies Max Furstenberg Entropy}
    Suppose that $(\G, \fL)$ has property RD and that $\mu$ has finite $\log(1+\fL)$-moment. Suppose that $\nu$ is $\mu$-stationary. If $\pi_{N}\prec \lambda_{\G}$, then
$$h_{\mu}(\nu)=h(\mu)=-2\lim_{n \to \infty}\frac{1}{n}\sum_{u \in \Irr(\hat{\G})}\mu^{*n}(u) \log \langle (f_{u} \otimes \id)(U)\Lambda_{\nu}(1), \Lambda_{\nu}(1)\rangle_{\nu}.$$
\end{thm}
\begin{proof}
    By Lemma \ref{bound of entropy of nth convolution power}, there exist constants $k, D>0$ such that for all $n \geq 1$,
$$H(\mu^{*n}) \leq \sum_{u \in \Irr(\hat{\G})} \mu^{*n}(u) \log \frac{(1+\fL(u))^{2k}}{\langle (f_{u} \otimes \id)(U) \Lambda_{\nu}(1), \Lambda_{\nu}(1)\rangle_{\nu}^{2}}+D.$$
    Therefore,
    \begin{align*}
        h(\mu)&=\lim_{n \to \infty} \frac{1}{n}H(\mu^{*n}) = \liminf_{n \to \infty} \frac{1}{n}H(\mu^{*n})  \\& \leq 2 \liminf_{n \to \infty} \biggl\{\frac{k}{n}\sum_{u \in \Irr(\hat{\G})}\mu^{*n}(u) \log(1+\fL(u))-\frac{1}{n}\sum_{u \in \Irr(\hat{\G})}\mu^{*n}(u) \log \langle (f_{u} \otimes \id)(U) \Lambda_{\nu}(1), \Lambda_{\nu}(1)\rangle_{\nu} \biggr\}.
    \end{align*}
    
    By Theorem \ref{Lyaponuv exponent vanishes}, we have $\Lc_{1+\fL}(\G, \mu)=0$. Since $\nu$ is $\mu$-stationary, Proposition \ref{Stationarity Proposition} implies that $\Omega$ is $\omega_{1,1}\triangleleft\mu$-stationary.  Thus, altogether with Proposition \ref{formula of Furstenberg entropy of the crossed product} and Proposition \ref{pi=rho}, we have
    \begin{align*}
        h(\mu) & \leq 2\liminf_{n \to \infty}\biggl[\frac{1}{n}\sum_{u \in \Irr(\hat{\G})}\mu^{*n}(u)(-\log)(\langle (f_{u} \otimes \id)(U) \Lambda_{\nu}(1), \Lambda_{\nu}(1)\rangle_{\nu}) \biggr]\\& \leq 2 \limsup_{n \to \infty} \biggl[\frac{1}{n}\sum_{u \in \Irr(\hat{\G})}\mu^{*n}(u)(-\log)(\langle (f_{u} \otimes \id)(U) \Lambda_{\nu}(1), \Lambda_{\nu}(1)\rangle_{\nu}) \biggr] \\& \leq 2 \limsup_{n \to \infty} \biggl[\frac{1}{n} \sum_{u \in \Irr(\hat{\G})}\mu^{*n}(u) \langle (f_{u} \otimes \id)(-\log \nabla_{\Omega}^{\frac{1}{2}}) \Lambda_{\nu}(1), \Lambda_{\nu}(1) \rangle_{\nu} \biggr] \\&=2 \limsup_{n \to \infty} \frac{1}{2n}h_{(\omega_{1,1}\triangleleft \mu)^{*n}}(N \rtimes \G, \Omega)\\&=h_{\omega_{1,1}\triangleleft \mu}(N \rtimes \G, \Omega)=h_{\mu}(\nu) \\& \leq h(\mu).
        \end{align*}
        \end{proof}

In particular, the amenability of an action implies maximality of the Furstenberg entropy.

\begin{cor}
    Suppose that $(\G, \fL)$ has property RD and that $\mu$ has finite $\log(1+\fL)$-moment. Suppose that $\nu$ is $\mu$-stationary. If $\alpha:\G \curvearrowright N$ is an amenable action, then
$$h_{\mu}(\nu)=h(\mu)=-2\lim_{n \to \infty}\frac{1}{n}\sum_{u \in \Irr(\hat{\G})}\mu^{*n}(u) \log \langle (f_{u} \otimes \id)(U)\Lambda_{\nu}(1), \Lambda_{\nu}(1)\rangle_{\nu}.$$
\end{cor}
\begin{proof}
    Since $N$ admits a normal faithful state $\nu$, it is a $\sigma$-finite von Neumann algebra. By Proposition \ref{amenability implies weak containment}, we have $\pi_{N}\prec \lambda_{\G}$. The result then follows from Theorem \ref{weak containment Implies Max Furstenberg Entropy}.    \end{proof}

\subsection{Invariant sates}
Now, we consider in particular the case of an invariant state. First, as in \cite[Proposition 3.13]{Jan26}, we establish several equivalent conditions for an invariant state. Let $\G$ be a unimodular discrete quantum group. Let $(N, \alpha)$ be a $\G$-dynamical system, and let $\nu$ be a normal faithful state on $N$. For simplicity, we will again write $\Omega=\tilde{\nu}$, which is a normal faithful hyperstate on $N \rtimes \G$. Note that, since we consider an action of a unimodular discrete quantum group $\G$, we have $\hat{\nabla}=1$. Let $D_{t}:=(d\nu \circ \alpha:d\nu)_{t}$.
\begin{prop}\label{equivalent conditions for invariant state}
    The following conditions are equivalent.

    (1) $\nu$ is an invariant state, that is, $f*\nu=f(1)\nu$ for every $f \in \ell^{1}(\G)$.

    (2) $\Omega$ is $\omega_{1,1} \triangleleft f$-stationary for every $f \in \Prob(\G)$.

    (3) $\Omega$ is a hypertrace, that is, $\Omega((a \otimes 1)x)=\Omega(x(a \otimes 1))$ for every $a \in L^{\infty}(\hat{\G})$ and $x \in N \rtimes \G$.
    
    (4) $\fP_{\Omega}:N \rtimes \G \to L^{\infty}(\hat{\G})$ is a conditional expectation.
    
    (5) $(d\nu \circ \alpha:d\nu)_{t}=1$ for every $t \in \R$.
    
If $\mu \in \Prob(\G)$ is nondegenerate, then the above conditions are also equivalent to

    (6) $h_{\mu}(\nu)=0$.
    
    If we further assume that $\mu \in \Prob(\G)$ is nondegenerate with finite entropy, then the above conditions are also equivalent to

    (7) $(N \rtimes \G, \Omega)_{\textrm{RN}}=(L^{\infty}(\hat{\G}),h).$
\end{prop}
\begin{proof}
    (1) $\iff$ (2) This is an immediate consequence of Proposition \ref{Stationarity Proposition}.
    
    (1) $\iff$ (3) Let $u, u' \in \Irr(\hat{\G})$, $1 \leq k,l \leq n_{u}$, and $1 \leq k',l' \leq n_{u'}$. Let $f \in \ell^{1}(\G)$ be defined by $f(x)=\langle x \eta_{u,k,l}, \eta_{u',k',l'} \rangle$ where $\eta_{u,k,l} = n_u^{\frac{1}{2}}\Lambda_h(v_{u,k,l})$. Then $f(1)=\delta_{u, u'} \delta_{k, k'} \delta_{l, l'}$. For any $x \in \ell^{\infty}(\G)$, we have
    \begin{align*}
        (f*\nu)(x)&=(f \otimes \nu)\alpha(x)=\langle\alpha(x)(\eta_{u,k,l} \otimes \Lambda_{\nu}(1)), \eta_{u',k',l'} \otimes \Lambda_{\nu}(1) \rangle_{h \otimes \nu}\\&=\Omega(n_{u}^\frac{1}{2} n_{u'}^{\frac{1}{2}}[(v_{u',k',l'}^{*} \otimes 1)\alpha(x)](v_{u,k,l} \otimes 1)).
    \end{align*}
    On the other hand,
    \begin{align*}
        \Omega((v_{u,k,l} \otimes 1)[(v_{u',k',l'}^* \otimes 1)\alpha(x)])&=h(v_{u,k,l}v_{u',k',l'}^*)\nu(x)=n_{u}^{-\frac{1}{2}} n_{u'}^{-\frac{1}{2}} \delta_{u,u'} \delta_{k,k'} \delta_{l,l'} \nu(x)\\&=n_{u}^{-\frac{1}{2}} n_{u'}^{-\frac{1}{2}} f(1)\nu(x).
    \end{align*}
    Using the fact that the Hopf $^*$-algebra of matrix coefficients of $\hat{\G}$ is weak$^{*}$-dense in $L^{\infty}(\hat{\G})$ together with the above two identities, we deduce that $\nu$ is invariant if and only if $\Omega$ is a hypertrace.

    (3) $\iff$ (4) This is an immediate consequence of \cite[Lemma 3.1]{Zho24a}.

    (1) $\iff$ (5) This is an immediate consequence of \cite[Theorem 4.1]{Y03a}.

    Now, assume that $\mu$ is nondegenerate. Note that by Lemma \ref{Technical Conditions Lemma}, $\omega_{1,1}\triangleleft\mu$ is strongly generating.
    
    (4) $\iff$ (6) This is an immediate consequence of \cite[Lemma 5.14]{DP22}, where we note that $\fP_\Omega$ is the unique $\Omega$-preserving normal conditional expectation (e.g. using \cite[Theorem, p.~309]{Tak72}).

    Now, assume that $\mu$ is nondegenerate and has finite entropy.

    (6) $\iff$ (7) This is an immediate consequence of \cite[Theorem 3.6]{Zho24b}.    
\end{proof}

Combining equivalent characterizations of state-preserving actions of discrete groups on von Neumann algebras with the Furstenberg entropy formula in \cite[Example 5.5]{DP22}, \cite[Proposition 3.4]{Jan26} yields an immediate proof that an infinite discrete group $G$ cannot admit a normal faithful $\mu$-stationary state for any nondegenerate $\mu \in \Prob(G)$. Using similar arguments, we show that an infinite unimodular discrete quantum group $\G$ cannot admit a normal faithful $\mu$-stationary state for any nondegenerate $\mu \in \Prob(\G)$. Although a more general version of the following result was proved in \cite[Theorem 2.5]{K13}, we include our proof here, as combining our results with known computations in the literature yields a much more direct and elementary proof in this setting.

\begin{prop}\label{infinite DQG cannot admit a normal faithful stationary state}
    Let $\G$ be a unimodular discrete quantum group. If there exists a normal faithful $\mu$-stationary state on $\ell^{\infty}(\G)$ for some nondegenerate $\mu \in \Prob(\G)$, then it must be a scalar multiple of the Haar weight. In particular, if $\G$ is an infinite unimodular discrete quantum group, then $\ell^{\infty}(\G)$ cannot admit a normal faithful $\mu$-stationary state for any nondegenerate $\mu \in \Prob(\G)$.
\end{prop}
\begin{proof}
    Let $\G$ be a unimodular discrete quantum group. Suppose that $\ell^{\infty}(\G)$ admits a normal faithful $\mu$-stationary state $\nu$ for some nondegenerate $\mu \in \Prob(\G)$. Consider the action $\alpha=\Delta:\G \curvearrowright \ell^{\infty}(\G)$. Then, by Proposition \ref{Stationarity Proposition}, we have that $\Omega$ is an $\omega_{1,1}\triangleleft\mu$-stationary state on $\ell^{\infty}(\G)\rtimes\G \cong B(L^{2}(\hat{\G}))$. Hence, by \cite[Example 5.5]{DP22},
$$h_{\omega_{1,1}\triangleleft\mu}(\ell^{\infty}(\G)\rtimes\G, \Omega)=-\mathrm{Tr}(A_{(\omega_{1,1}\triangleleft \mu) * \Omega} \log A_{\Omega})+\mathrm{Tr}(A_{\Omega} \log A_{\Omega})=0,$$
    where $A_{(\omega_{1,1}\triangleleft \mu) * \Omega}, A_{\Omega} \in B(L^{2}(\hat{\G}))$ are the associated density operators, that is, $((\omega_{1,1}\triangleleft \mu) * \Omega)(T)=\textrm{Tr}(A_{(\omega_{1,1}\triangleleft \mu) * \Omega}T)$, and $\Omega(T)=\textrm{Tr}(A_{\Omega}T)$, for all $T \in B(L^{2}(\hat{\G}))$. Thus, by Proposition \ref{equivalent conditions for invariant state}, $\nu$ is a normal faithful invariant state on $\ell^{\infty}(\G)$, and hence coincides with the scalar multiple of the left Haar weight of $\G$. Since $\nu$ is a state, this implies that $\G$ is finite, which proves the result.    \end{proof}
Now we specialize to the case of invariant states as a corollary of Theorem \ref{weak containment Implies Max Furstenberg Entropy}.

\begin{cor}\label{invariant state amenable action, asymptotic entropy zero}
    Suppose that $\nu$ is an invariant state. Suppose that $(\G, \fL)$ has property RD and that $\mu \in \Prob(\Irr(\hat{\G}))$ has finite $\log(1+\fL)$-moment.
    
    (1) If $\pi_{N}\prec \lambda_{\G}$, then $h(\mu)=0$.
    
    (2) If, in addition, $\mu$ is nondegenerate, then
    $$\alpha:\G \curvearrowright N \textnormal{ is an amenable action} \iff h(\mu)=0 \iff \G \textnormal{ is amenable.}$$
\end{cor}
\begin{proof}
    (1) Since $\nu$ is invariant, Proposition \ref{equivalent conditions for invariant state} implies that $h_{\mu}(\nu)=0$. In fact, by \cite[Lemma 5.14]{DP22}, this implication holds even without assuming that $\mu$ is nondegenerate. On the other hand, Theorem \ref{weak containment Implies Max Furstenberg Entropy} yields $h_{\mu}(\nu)=h(\mu)$. Therefore, $h(\mu)=0$.
    
    (2) First, since $N$ has an invariant state, \cite[Theorem 4.7]{M18} implies that $\alpha:\G \curvearrowright N$ is an amenable action if and only if $\G$ is amenable. Moreover, if $\alpha:\G \curvearrowright N$ is an amenable action, then Proposition \ref{amenability implies weak containment} implies that $\pi_{N} \prec \lambda_{\G}$, and hence $h(\mu)=0$ by (1).
    
    Now, suppose that $\mu$ is nondegenerate. Then by Lemma \ref{Technical Conditions Lemma}, $\omega_{1,1} \triangleleft \mu$ is strongly generating. If $h(\mu)=0$, then it follows from \cite[Corollary 5.16]{DP22} that the ($\omega_{1,1} \triangleleft \mu$)-Poisson boundary $\fB_{\omega_{1,1} \triangleleft \mu}$ is trivial, that is, $\fB_{\omega_{1,1} \triangleleft \mu}=L^{\infty}(\hat{\G})$. By \cite[Proposition 2.4]{DP22}, $\fB_{\omega_{1,1} \triangleleft \mu}$ is injective. Hence $L^{\infty}(\hat{\G})$ is injective. Since $\G$ is a unimodular discrete quantum group, it follows that $\G$ is amenable by \cite[Theorem 4.5]{Rua96}.
\end{proof}
\begin{rem}
    Indeed, for an invariant state $\nu$, we have $(\id \otimes \nu)(U)=1$. To see this, let $f \in \ell^{1}(\G)$ be defined by $f(x)=\langle x\Lambda_{h}(a), \Lambda_{h}(a) \rangle_{h}$, for some $a \in L^{\infty}(\hat{\G})$. Note that, by Proposition \ref{equivalent conditions for invariant state}, we have $(d\nu \circ \alpha:d\nu)_{t}=1$ for every $t \in \R$,  which implies that $\nabla_{\Omega}=1 \otimes \nabla_{\nu}$. Therefore,
    \begin{align*}
        (f \otimes \nu)(U)&=\langle U(\Lambda_{h}(a) \otimes \Lambda_{\nu}(1)), \Lambda_{h}(a) \otimes \Lambda_{\nu}(1) \rangle_{h \otimes \nu}\\&=\langle J_{\Omega}(\hat{J} \otimes J_{\nu})(\Lambda_{h}(a) \otimes \Lambda_{\nu}(1)), \Lambda_{h}(a) \otimes \Lambda_{\nu}(1) \rangle_{h \otimes \nu}\\&=\langle J_{\Omega}(\Lambda_{h}(a^{*}) \otimes \Lambda_{\nu}(1)), \Lambda_{h}(a) \otimes \Lambda_{\nu}(1) \rangle_{h \otimes \nu}\\&=\langle \Lambda_{h}(a) \otimes \Lambda_{\nu}(1), \Lambda_{h}(a) \otimes \Lambda_{\nu}(1) \rangle_{h \otimes \nu}=f(1),
    \end{align*}
    since
    \begin{align*}
        \Lambda_{h}(a) \otimes \Lambda_{\nu}(1)&=S_{\Omega}(\Lambda_{h}(a^{*}) \otimes \Lambda_{\nu}(1))=J_{\Omega}\nabla_{\Omega}^{\frac{1}{2}}(\Lambda_{h}(a^{*}) \otimes \Lambda_{\nu}(1))\\&=J_{\Omega}(1 \otimes \nabla_{\nu}^{\frac{1}{2}})(\Lambda_{h}(a^{*}) \otimes \Lambda_{\nu}(1))=J_{\Omega}(\Lambda_{h}(a^{*}) \otimes \Lambda_{\nu}(1)).
    \end{align*}
    This implies that $(\id \otimes \nu)(U)=1$. Consequently,
    $$\langle (f_{u} \otimes \id)(U) \Lambda_{\nu}(1), \Lambda_{\nu}(1)\rangle_{\nu}=f_{u}(1)=1,$$
    for all $u \in \Irr(\hat{\G})$. Hence, the entropy bound in Lemma \ref{bound of entropy of nth convolution power} simplifies considerably. In particular, if $(\G, \fL)$ has property RD, $\mu$ has finite $\log(1+\fL)$-moment, and $\pi_{N} \prec \lambda_{\G}$, then we can show directly from Theorem \ref{Lyaponuv exponent vanishes} that $h(\mu)=0$.    \end{rem}
\subsection{Radon--Nikodym factor}

Now, we turn to some conditions equivalent to the maximality of the Furstenberg entropy. Using the work in \cite{Zho25} and viewing the noncommutative Radon--Nikodym factor of the crossed product as the crossed product of the $W^{*}$-dynamical subsystem, the authors of \cite[Proposition 3.19]{Jan26} developed this approach in the case of actions of discrete groups on von Neumann algebras. In our setting, we can similarly use the work in \cite{Zho25} to obtain conditions involving the proper embedding of $\fB_{\omega _{1,1}\triangleleft \mu}$ into $N \rtimes \G$, where $\G$ is a unimodular discrete quantum group, $\mu \in \Prob(\G)$ is nondegenerate, $(N, \alpha)$ is a $\G$-dynamical system, and $\nu$ is a normal faithful $\mu$-stationary state on $N$.

In the group case, if $(\fA, G, \beta)$ is a W$^{*}$-dynamical system where $\fA$ is a von Neumann algebra, $G$ is a countable discrete group, and $\beta : G \to \mathrm{Aut}(\fA)$ is a group homomorphism, and if $\zeta$ is a normal faithful state on $\fA$, then by \cite[Theorem X.1.17]{T03}, we have
$$\sigma^{\tilde{\zeta}}_{t}(1 \otimes \lambda_{s})=(1 \otimes \lambda_{s}) \pi((D(\zeta \circ \beta_{s}) : D\zeta)_{t}),$$
for all $s \in G$ and $t \in \R$. The above formula naturally suggests defining $\fA_{\mathrm{RN}}$ to be the $G$-Radon--Nikodym factor of $(\fA, \zeta)$, namely, the von Neumann subalgebra of $\fA$ generated by the Connes cocycle derivatives $\{ (D(\zeta \circ \beta_{s}) : D\zeta)_{t} : s \in G, \, t \in \R \}$. Then, using basic properties of Connes cocycle derivatives, including the chain rule (\cite[Theorem VIII.3.7]{T03}), it is straightforward to check that $\fA_{\mathrm{RN}}$ is a $G$-invariant subalgebra and that $(\fA \rtimes G)_{\mathrm{RN}}=\fA_{\mathrm{RN}} \rtimes G$ holds. For details, see \cite[Definition 3.10, Proposition 3.11, and Proposition 3.12]{Jan26}.

In our setting, the natural candidate for the proper $\G$-Radon--Nikodym factor of $(N, \nu)$ is the von Neumann subalgebra of $N$ generated by the slice maps of Yamanouchi's Radon--Nikodym derivative. Using the $\alpha$-cocycle property of the adjoint of the Radon--Nikodym derivative (\cite[Theorem 3.7]{Y03a}), we obtain a quantum analogue of \cite[Theorem X.1.17]{T03}. This quantum analogue will show that this natural candidate is indeed the desired one. This will allow us to express conditions equivalent to the maximality of the Furstenberg entropy in terms of $\fH_{\mu}$ and $N$ itself, rather than $\fB_{\omega_{1,1} \triangleleft \mu}$ and $N \rtimes \G$.

Let $\G$ be a unimodular discrete quantum group, and let $(N, \alpha)$ be a $\G$-dynamical system. Let $\nu$ be a normal faithful state on $N$. Again, we write $\Omega=\tilde{\nu}$. As before, let $D_{t}:=(d \nu \circ \alpha : d \nu)_{t}=\nabla_{\Omega}^{it}(1 \otimes \nabla_{\nu}^{-it}) \in \ell
^{\infty}(\G) \otimes N$ for $t \in \R$.

\begin{defn}
    The $\G$-Radon--Nikodym factor of $(N, \nu)$ is the von Neumann subalgebra $N_{\textrm{RN}}$ of $N$ generated by 
    $$\{(f \otimes \id)((d\nu \circ \alpha : d\nu)_{t}) : f \in \ell^{1}(\G), \, t \in \R\}.$$
\end{defn}

We first show that the action $\alpha$ restricts to an action $\G \curvearrowright N_{\mathrm{RN}}$, and then $(N \rtimes \G)_{\mathrm{RN}}=N_{\mathrm{RN}} \rtimes \G$. Throughout, $N_{\mathrm{RN}}$ will always denote the $\G$-Radon-Nikodym factor as it is defined above and $(N \rtimes \G)_{\mathrm{RN}}$ will always denote the Radon-Nikodym factor as it is defined in Definition~\ref{RN Factor Definition}. The $\alpha$-cocycle property of the adjoint of the Radon--Nikodym derivative can be equivalently written,
$$(\id \otimes \alpha)(D_t)=(\Delta \otimes \id)(D_t) (1 \otimes D_{t}^{*}), \quad t \in \R.$$
Fix $f \in \ell^1(\G)$ and $t \in \R$. By definition of the $\G$-Radon--Nikodym factor, we have
\begin{align*}
    \alpha((f \otimes \id)(D_t))&=(f \otimes \id \otimes \id)(\id \otimes \alpha)(D_t)\\&=(f \otimes \id \otimes \id)((\Delta \otimes \id)(D_t)\cdot(1 \otimes D_{t}^{*})) \in \ell^{\infty}(\G) \otimes N_{\mathrm{RN}}.
\end{align*}
Indeed, by the definition of $N_{\mathrm{RN}}$, we have $D_t \in \ell^{\infty}(\G) \otimes N_{\mathrm{RN}}$, and hence
$$(f \otimes \id \otimes \id)(\Delta \otimes \id)(D_t) \in \ell^{\infty}(\G) \otimes N_{\mathrm{RN}}.$$
It follows that $\alpha(N_{\mathrm{RN}}) \subset \ell^{\infty}(\G) \otimes N_{\mathrm{RN}}$, so $\alpha$ restricts to an action $\G \curvearrowright N_{\mathrm{RN}}$.

We now show that $(N \rtimes \G)_{\mathrm{RN}}=N_{\mathrm{RN}} \rtimes \G$. We first recall some notation. For each $u \in \Irr(\hat \G)$, choose a unitary representative $v_{u} \in B(H_{u}) \otimes L^{\infty}(\hat \G)$. Let $n_{u}=\dim H_{u}$ and write $v_{u}=(v_{u,k,l})_{k,l}$ in matrix form. Let $\eta_{u,k,l}=n_{u} ^{\frac{1}{2}}\Lambda_{h}(v_{u,k,l}) \in L^{2}(\hat \G)$. First, using standard arguments (see, for example, \cite[Chapter 7]{DR21}) and the $\alpha$-cocycle property of the adjoint of the Radon--Nikodym derivative (\cite[Theorem 3.7]{Y03a}), we obtain
\begin{align*}
    \alpha(( \langle \cdot \, \eta_{u,k,l}, \eta_{u', k', l'} \rangle \otimes \id)(D_{t}))&=(\langle \cdot \, \eta_{u, k, l}, \eta_{u', k', l'} \rangle \otimes \id \otimes \id)((\Delta \otimes \id)(D_{t}) \cdot (1 \otimes D_{t}^{*}))\\&=\delta_{u, u'} \delta_{l, l'} \sum_{l_{0}} (v_{u, k', l_{0}}^{*} \otimes 1)D_{t} (v_{u, k, l_{0}} \otimes 1)D_{t}^{*}\\&=\delta_{u, u'} \delta_{l, l'} \sum_{l_{0}} (v_{u, k', l_{0}}^{*} \otimes 1)\sigma_{t}^{\Omega}(v_{u, k, l_{0}} \otimes 1) \in (N \rtimes \G)_{\mathrm{RN}},
\end{align*}
for all $u, u' \in \Irr(\hat{\G})$, $1 \leq k,l \leq n_{u}$, $1 \leq k',l' \leq n_{u'}$, and $t \in \R$. Since $\{\eta_{u,k,l}\}_{u,k,l}$ forms an orthonormal basis of $L^2(\hat{\G})$, we have $\alpha(N_{\mathrm{RN}}) \subset (N \rtimes \G)_{\mathrm{RN}}$. It follows that $N_{\mathrm{RN}} \rtimes \G \subset (N \rtimes \G)_{\mathrm{RN}}$.

We now show that $(N \rtimes \G)_{\mathrm{RN}} \subset N_{\mathrm{RN}} \rtimes \G$. Fix $u \in \Irr(\hat{\G}), \, 1 \leq k,l \leq n_u$, and $t \in \R$. By the previous calculation, we have
$$\alpha(( \langle \cdot \, \eta_{u,k,l}, \eta_{u, k', l} \rangle \otimes \id)(D_{t}))=\sum_{l_{0}} (v_{u, k', l_{0}}^{*} \otimes 1)\sigma_{t}^{\Omega}(v_{u, k, l_{0}} \otimes 1),$$
for every $1 \leq k' \leq n_u$. Since $v_u$ is unitary and $\hat\G$ is of Kac type, $\delta_{l,l_0}1=\sum_{k'}v_{u,k',l}v_{u,k',l_0}^{*},$
for every $1 \leq l_0 \leq n_u$. Therefore,
\begin{align*}
    \sum_{k'} (v_{u,k',l} \otimes 1)\alpha(( \langle \cdot \, \eta_{u,k,l}, \eta_{u, k', l} \rangle \otimes \id)(D_{t}))&=\sum_{k', l_0}(v_{u,k',l} \otimes 1)(v_{u,k',l_0}^{*} \otimes 1)\sigma_{t}^{\Omega}(v_{u,k,l_0} \otimes 1)\\&=\sum_{l_0} \delta_{l,l_0}\sigma_{t}^{\Omega}(v_{u,k,l_0} \otimes 1)\\&=\sigma_{t}^{\Omega}(v_{u,k,l} \otimes 1).
\end{align*}
It follows that $\sigma_{t}^{\Omega}(v_{u,k,l} \otimes 1) \in N_{\mathrm{RN}} \rtimes \G$, for all $u \in \Irr(\hat{\G}), \, 1 \leq k,l \leq n_u$, and $t \in \mathbb{R}$. Since the Hopf $^*$-algebra of matrix coefficients is weakly dense in $L^{\infty}(\hat{\G})$, and $\sigma_{t}^{\Omega}$ is normal, we obtain $\sigma_{t}^{\Omega}(a \otimes 1) \in N_{\mathrm{RN}} \rtimes \G$, for every $a \in L^{\infty}(\hat{\G})$ and $t \in \R$. It follows that $(N \rtimes \G)_{\mathrm{RN}} \subset N_{\mathrm{RN}} \rtimes \G$. Combining this with the reverse inclusion proved above, we conclude that $(N \rtimes \G)_{\mathrm{RN}}=N_{\mathrm{RN}} \rtimes \G$. We summarize the preceding discussion in the following proposition.

\begin{prop}\label{RN-factor of crossed product is crossed product of subdynamical system}
    Let $\G$ be a unimodular discrete quantum group, and let $(N, \alpha)$ be a $\G$-dynamical system. Let $\nu$ be a normal faithful state on $N$. Then $\alpha$ restricts to an action $\G \curvearrowright N_{\mathrm{RN}}$, and hence $(N_{\mathrm{RN}}, \alpha)$ is a $\G$-dynamical system. Moreover, 
    $$(N \rtimes \G)_{\mathrm{RN}}=N_{\mathrm{RN}} \rtimes \G.$$
\end{prop}
\begin{rem} \label{rem for equiv. condis. for invariant state}
    In Proposition \ref{equivalent conditions for invariant state}, in order to obtain the equivalence of (1)--(5) and (7), we assume that $\mu \in \Prob(\G)$ is nondegenerate with finite entropy. However, the preceding proposition shows that (1)--(5) are in fact equivalent to (7), even without these assumptions on $\mu$. Indeed,
$$D_{t}=1, \text{ for all } t \in \R \iff N_{\mathrm{RN}}=\C \iff (N \rtimes \G)_{\mathrm{RN}}=L^{\infty}(\hat{\G}).$$
\end{rem}

To formulate conditions equivalent to the maximality of the Furstenberg entropy in terms of $\fH_{\mu}$ and $N$ itself, rather than $\fB_{\omega_{1,1} \triangleleft \mu}$ and $N \rtimes \G$, we first need to show that, under suitable conditions, if the crossed product of two $\G$-dynamical systems are isomorphic, then the underlying von Neumann algebras are also isomorphic.

\begin{lem}\label{isomorphic crossed product implies isomorphic vNA}
    Let $\G$ be a unimodular discrete quantum group. Let $(N, \alpha)$ and $(M, \beta)$ be two $\G$-dynamical systems. Let $\nu$ and $\zeta$ be normal faithful states on $N$ and $ M$, respectively. Suppose that there exists a state-preserving $(L^{\infty}(\hat{\G}) \otimes 1)$-bimodular $*$-isomorphism
$$Q : (N \rtimes_{\alpha} \G, \tilde{\nu}) \to (M \rtimes_{\beta} \G, \tilde{\zeta}).$$
    Suppose further that $N \rtimes_{\alpha} \G$ is RN-irreducible, that is, $(N \rtimes_{\alpha} \G)_{\mathrm{RN}}=N \rtimes_{\alpha}\G$. Let
 $$P:=\beta^{-1} \circ E_{\beta} \circ Q \circ \alpha:N \to M,$$
    where $E_{\beta}:M \rtimes_{\beta} \G \to \beta(M)$ is the canonical equivariant conditional expectation. Then $Q(\alpha(N))=\beta(M)$, and $P:(N, \nu, \alpha) \to (M, \zeta, \beta)$ is a state-preserving equivariant $*$-isomorphism.
\end{lem}

\begin{rem}
    By \cite[Corollary VIII.1.4]{T03}, the existence of such a $*$-isomorphism $Q$ implies that
$$Q(\sigma_{t}^{\tilde{\nu}}(a \otimes 1))=\sigma_{t}^{\tilde{\zeta}}(Q(a \otimes 1))=\sigma_{t}^{\tilde{\zeta}}(a \otimes 1),$$
    for all $a \in L^{\infty}(\hat{\G})$ and $t \in \R$. It follows that $N \rtimes_{\alpha} \G$ is RN-irreducible if and only if $M \rtimes_{\beta} \G$ is RN-irreducible.
\end{rem}

\begin{proof}[Proof of Lemma \ref{isomorphic crossed product implies isomorphic vNA}]
    Let $E_{\alpha}:N \rtimes_{\alpha} \G \to \alpha(N)$ be the canonical equivariant conditional expectation. First, we will show that $Q(\alpha(N))=\beta(M)$. We begin by proving that $Q(\alpha(N)) \subset \beta(M)$. For this purpose, we first establish that $E_{\beta}Q=QE_{\alpha}$. 
    
    Before presenting the proof, we first carry out some preliminary computations. As before, let $D_{t}=(d \nu \circ \alpha : d \nu)_{t}=\nabla_{\tilde{\nu}}^{it}(1 \otimes \nabla_{\nu}^{-it}) \in \ell
^{\infty}(\G) \otimes N$ for $t \in \R$. Note that for every $a \in L^{\infty}(\hat{\G})$, we have
$$\sigma_{t}^{\tilde{\nu}}(a \otimes 1)=\nabla_{\tilde{\nu}}^{it} (a \otimes 1) \nabla_{\tilde{\nu}}^{-it}=D_{t}(a \otimes 1)D_{t}^{*},$$
and since $\hat{W}^{\mathrm{op}} \in L^{\infty}(\hat{\G}) \otimes \ell^{\infty}(\G)'$, we have
\begin{align*}
    \hat{\alpha}(\sigma_{t}^{\tilde{\nu}}(a \otimes 1))&=(\hat{\Delta}^{\mathrm{op}} \otimes \id)(D_{t} (a \otimes 1) D_{t}^{*})=(\hat{W}^{\mathrm{op}*} \otimes 1)(1 \otimes D_{t}(a \otimes 1)D_{t}^{*})(\hat{W}^{\mathrm{op}} \otimes 1)\\&=(1 \otimes D_{t})(\hat{W}^{\mathrm{op}*}(1 \otimes a)\hat{W}^{\mathrm{op}} \otimes 1)(1 \otimes D_{t}^{*})
=(\id \otimes \sigma_{t}^{\tilde{\nu}})(\hat{\Delta}^{\mathrm{op}}(a) \otimes 1).
\end{align*}
Therefore, for any $a_1, \ldots, a_k \in L^{\infty}(\hat{\G})$ and $t_1, \ldots, t_k \in \R$,
\begin{align*}
    E_{\alpha}\biggl(\prod_{i=1}^{k} \sigma_{t_{i}}^{\tilde{\nu}}(a_{i} \otimes 1)\biggr)&=(h \otimes \id)\hat{\alpha}\biggl(\prod_{i=1}^{k} \sigma_{t_{i}}^{\tilde{\nu}}(a_{i} \otimes 1)\biggr)\\&=(h \otimes \id)\biggl(\prod_{i=1}^{k} (\id \otimes \sigma_{t_{i}}^{\tilde{\nu}})(\hat{\Delta}^{\mathrm{op}}(a_{i}) \otimes 1)\biggr).
\end{align*}
    
    Now, Consider an element of the form $z:=\prod_{i=1}^{k} \sigma_{t_{i}}^{\tilde{\nu}}(a_{i} \otimes 1) \in N \rtimes_{\alpha} \G$, where $t_{i} \in \R$ and $a_{i} \in L^{\infty}(\hat{\G})$. Then we have
    \begin{align*}
        E_{\beta}(Q(z))&=E_{\beta}\biggl(\prod_{i=1}^{k} \sigma_{t_{i}}^{\tilde{\zeta}}(a_{i} \otimes 1)\biggr)\\&=(h \otimes \id)\biggl(\prod_{i=1}^{k} (\id \otimes \sigma_{t_{i}}^{\tilde{\zeta}})(\hat{\Delta}^{\mathrm{op}}(a_{i}) \otimes 1)\biggr).
    \end{align*}
    On the other hand,
    \begin{align*}
        Q(E_{\alpha}(z))&=Q\Biggl((h \otimes \id)\biggl(\prod_{i=1}^{k} (\id \otimes \sigma_{t_{i}}^{\tilde{\nu}})(\hat{\Delta}^{\mathrm{op}}(a_{i}) \otimes 1)\biggr)\Biggr)\\&=(h \otimes \id)\biggl(\prod_{i=1}^{k} (\id \otimes \sigma_{t_{i}}^{\tilde{\zeta}})(\hat{\Delta}^{\mathrm{op}}(a_{i}) \otimes 1)\biggr).
    \end{align*}
    Therefore, $E_{\beta}(Q(z))=Q(E_{\alpha}(z))$. Since $N \rtimes_{\alpha} \G=(N \rtimes_{\alpha}\G)_{\mathrm{RN}}$, and the linear span of such elements $z$ is weak$^{*}$-dense in $N \rtimes_{\alpha} \G$, the normality of $E_{\alpha}, E_{\beta}$ and $Q$ yields that $E_{\beta}Q=QE_{\alpha}$. It follows that
$$Q(\alpha(N))=Q(E_{\alpha}(\alpha(N)))=E_{\beta}(Q(\alpha(N))) \subset \beta(M).$$
    By symmetry, the same argument applied to $Q^{-1}$ gives $ Q^{-1}(\beta(M)) \subset \alpha(N)$. Equivalently, $\beta(M) \subset Q(\alpha(N))$, and hence $Q(\alpha(N))=\beta(M)$. Consequently, $P:N \to M$ is a $*$-isomorphism.
    
    Now, using $W \in \ell^{\infty}(\G) \otimes L^{\infty}(\hat{\G})$, we can show that $Q:(N \rtimes_{\alpha} \G, \Delta^{l} \otimes \id) \to (M \rtimes_{\beta} \G, \Delta^{l} \otimes \id)$ is equivariant. Since $E_{\beta}:(M \rtimes_{\beta} \G, \Delta^{l} \otimes \id) \to (\beta(M), \Delta \otimes \id)$ is equivariant, it follows that $P:(N, \alpha) \to (M, \beta)$ is also equivariant. Moreover, for any $x \in N$, since $Q(\alpha(x)) \in \beta(M)$, we have $P(x)=\beta^{-1}(Q(\alpha(x)))$. Since $Q:(N \rtimes_{\alpha} \G, \tilde{\nu}) \to (M \rtimes_{\beta} \G, \tilde{\zeta})$ is state-preserving, we have
$$\zeta(P(x))=\tilde{\zeta}(Q(\alpha(x)))=\tilde{\nu}(\alpha(x))=\nu(x).$$
Thus, $P:(N, \nu) \to (M, \zeta)$ is state-preserving.
\end{proof}
\begin{thm}\label{equiv. condis. for max Furstenberg entropy}
    Let $\G$ be a unimodular discrete quantum group, and let $(N, \alpha)$ be a $\G$-dynamical system. Let $\mu \in \Prob(\G)$ be nondegenerate with finite entropy. Let $\nu$ be a normal faithful $\mu$-stationary state on $N$. Then the following conditions are equivalent.

    (1) $h_{ \mu}(\nu)=h(\mu)$.

    (2) There exists a state-preserving $(L^{\infty}(\hat{\G}) \otimes 1)$-bimodular UCP map
$$\fP:(\fB_{\omega_{1,1} \triangleleft \mu}, \zeta_{\omega_{1,1} \triangleleft \mu}) \to (N \rtimes \G, \Omega).$$

    (3) There exists a state-preserving $(L^{\infty}(\hat{\G}) \otimes 1)$-bimodular $*$-isomorphism
$$\fP:(\fB_{\omega_{1,1} \triangleleft \mu}, \zeta_{\omega_{1,1} \triangleleft \mu}) \to (N_{\mathrm{RN}} \rtimes \G, \Omega|_{N_{\mathrm{RN}} \rtimes \G}).$$

    (4) There exists a state-preserving $(\Delta, \alpha)$-equivariant UCP map
$$\fP_{0}:(\fH_{\mu}, \zeta_{\mu}) \to (N, \nu).$$

    (5)  There exists a state-preserving $(\Delta, \alpha)$-equivariant $*$-isomorphism
$$\fP_{0}:(\fH_{\mu}, \zeta_{\mu}) \to (N_{\mathrm{RN}}, \nu|_{N_{\mathrm{RN}}}).$$
\end{thm}
\begin{proof}
    (1) $\implies$ (3) By Proposition~\ref{RN-factor of crossed product is crossed product of subdynamical system}, we have $(N \rtimes \G)_{\mathrm{RN}}=N_{\mathrm{RN}} \rtimes \G$. Thus, the claim is an immediate consequence of \cite[Corollary 4.4]{Zho25}.

    (3) $\implies$ (2) This is immediate.

    (2) $\implies$ (1) By \cite[Theorem 3.2]{Zho25}, we have
$$h(\mu)=h_{\omega_{1,1} \triangleleft \mu}(\fB_{\omega_{1,1} \triangleleft \mu}, \zeta_{\omega_{1,1} \triangleleft \mu}) \leq h_{\mu}(\nu) \leq h(\mu).$$
    
    (5) $\implies$ (4) This is immediate.

    (4) $\implies$ (2) By \cite[Theorem 2.4]{KNR14}, we have $\fH_{\mu} \rtimes_{\Delta} \G \cong \fB_{\omega_{1,1} \triangleleft \mu}$. Since $\zeta_{\mu}$ is a normal faithful $\mu$-stationary state, we have $\widetilde{\zeta_{\mu}}$ is a normal ($\omega_{1,1} \triangleleft \mu$)-stationary hyperstate on $\fB_{\omega_{1,1} \triangleleft \mu}$. By exactly the same argument as in \cite[Lemma 3.18]{Jan26}, we have that $\zeta_{\omega_{1,1} \triangleleft \mu}$ is the unique normal ($\omega_{1,1} \triangleleft \mu$)-stationary hyperstate on $\fB_{\omega_{1,1} \triangleleft \mu}$. More precisely, by \cite[Theorem 4.1]{DP22}, the identity map is the unique normal $(L^{\infty}(\hat{\G})\otimes 1)$-bimodular ucp map from $\fB_{\omega_{1,1} \triangleleft \mu}$ to itself. Also, \cite[Theorem 3.2(1)]{Zho24a} gives the bijection between the set of normal $(L^{\infty}(\hat{\G}) \otimes 1)$-bimodular UCP maps and the set of normal ($\omega_{1,1} \triangleleft \mu$)-stationary hyperstates on $\fB_{\omega_{1,1} \triangleleft \mu}$. Hence, $\zeta_{\omega_{1,1} \triangleleft \mu}$ is the unique normal ($\omega_{1,1} \triangleleft \mu$)-stationary hyperstate on $\fB_{\omega_{1,1} \triangleleft \mu}$. The desired map is then $\fP := \id\otimes \fP_0$, which is clearly a $(L^\infty(\hat\G)\otimes 1)$-bimodular UCP map with the appropriate range, and it can be checked to be state-preserving using the above remarks.

    (3) $\implies$ (5) Since $\Omega|_{N_{\mathrm{RN}} \rtimes \G}=\widetilde{\nu|_{N_{\mathrm{RN}}}}$, we have a state-preserving $(L^{\infty}(\hat{\G}) \otimes 1)$-bimodular $*$-isomorphism $\fP:(\fB_{\omega_{1,1} \triangleleft \mu}, \zeta_{\omega_{1,1} \triangleleft \mu}) \to (N_{\mathrm{RN}} \rtimes \G, \widetilde{\nu|_{N_{\mathrm{RN}}}})$. Also, using the same argument as before, we have a state-preserving $(L^{\infty}(\hat{\G}) \otimes 1)$-bimodular $*$-isomorphism $Q:(\fH_{\mu} \rtimes_{\Delta} \G, \widetilde{\zeta_{\mu}}) \to (\fB_{\omega_{1,1} \triangleleft \mu}, \zeta_{\omega_{1,1} \triangleleft \mu})$. Therefore,
$$\fP \circ Q:(\fH_{\mu} \rtimes_{\Delta} \G, \widetilde{\zeta_{\mu}}) \to (N_{\mathrm{RN}} \rtimes \G, \widetilde{\nu|_{N_{\mathrm{RN}}}})$$
    is a state-preserving $(L^{\infty}(\hat{\G}) \otimes 1)$-bimodular $*$-isomorphism. Since $N_{\mathrm{RN}} \rtimes \G=(N \rtimes \G)_{\mathrm{RN}}$ is RN-irreducible, the conclusion follows from Lemma \ref{isomorphic crossed product implies isomorphic vNA}.    \end{proof}
\begin{rem}\label{inverse is the Poisson transform}
    In the previous theorem, the inverse of the map $\fP_{0}:\fH_{\mu} \to N_{\mathrm{RN}}$ in (5) is given by the Poisson transform of $N_{\mathrm{RN}}$ associated with $\nu|_{N_{\mathrm{RN}}}$, that is,
    $$\fP_{0}^{-1}(x)=(\id \otimes \nu|_{N_{\mathrm{RN}}})\alpha(x), \quad x \in N_{\mathrm{RN}}.$$
    To see this, note that the map $\fP_{0}^{-1}:(N_{\mathrm{RN}}, \nu|_{N_{\mathrm{RN}}}) \to (\fH_{\mu}, \zeta_{\mu})$ is a state-preserving $(\alpha, \Delta)$-equivariant $*$-isomorphism. Hence, for any $x \in N_{\mathrm{RN}}$,
$$\fP_{0}^{-1}(x)=(\id \otimes \mu)\Delta(\fP_{0}^{-1}(x))=(\id \otimes \mu)(\id \otimes \fP_{0}^{-1})\alpha(x)=(\id \otimes \nu)\alpha(x).$$
    This proves the claim.
\end{rem}

Recall that, using the equivalent conditions for an invariant state, we showed in Proposition \ref{infinite DQG cannot admit a normal faithful stationary state} that an infinite unimodular discrete quantum group $\G$ cannot admit a normal faithful $\mu$-stationary state for any nondegenerate $\mu \in \Prob(\G)$. Using the preceding theorem, we can also show that if $\G$ is a non-amenable unimodular discrete quantum group, then no left coideal admits a normal faithful $\mu$-stationary state with maximal Furstenberg entropy for any nondegenerate $\mu \in \Prob(\G)$ with finite entropy. Recall that $N$ is a left coideal of $\G$ if $N$ is a von Neumann subalgebra of $\ell^{\infty}(\G)$ such that $\Delta(N) \subset \ell^{\infty}(\G) \otimes N$, so that we can consider the restricted action $\Delta : \G \curvearrowright N$.

\begin{prop} \label{left coideal max Furstenberg entropy case}
    Let $\G$ be a unimodular discrete quantum group, and let $N$ be a left coideal of $\G$. If there exists a normal faithful $\mu$-stationary state $\nu$ on $N$ with maximal Furstenberg entropy for some nondegenerate $\mu \in \Prob(\G)$ with finite entropy, then 
    $$\fH_{\mu}=N_{\mathrm{RN}}=\C.$$
    Consequently, $\nu$ is an invariant state and $\G$ is amenable. In particular, if $\G$ is non-amenable, then no left coideal of $\G$ admits a normal faithful $\mu$-stationary state with maximal Furstenberg entropy for any nondegenerate $\mu \in \Prob(\G)$ with finite entropy.
\end{prop}
\begin{proof}
    Suppose that there exists a normal faithful $\mu$-stationary state $\nu$ on $N$ with maximal Furstenberg entropy for some nondegenerate $\mu \in \Prob(\G)$ with finite entropy. By Proposition~\ref{RN-factor of crossed product is crossed product of subdynamical system}, $N_{\mathrm{NR}}$ is a coideal. Then, since $\G$ is unimodular (and hence has trivial scaling automorphism group) it follows from \cite[Theorem 3.1]{FK18} (see also the exposition in \cite{Kas18}) that there is a nonzero orthogonal projection $p\in Z(N_{\mathrm{RN}})$ such that $\Delta(p)(1\otimes p) = p\otimes p = \Delta(p)(p\otimes 1)$ and $px = \epsilon(x)p$ for every $x\in N_{\mathrm{RN}}$. It follows from the first set of equalities above that
    $$\Delta(p)((p \otimes p)+(1-p) \otimes (1-p))=\Delta(p).$$
    Hence,
    $$0 \leq \Delta(p) \leq p \otimes p+(1-p) \otimes (1-p).$$
    Since $h_{\mu}(\nu)=h(\mu)$, Theorem \ref{equiv. condis. for max Furstenberg entropy} yields a state-preserving equivariant $*$-isomorphism $Q:(\fH_{\mu}, \zeta_{\mu}, \Delta) \to (N_{\mathrm{RN}}, \nu|_{N_{\mathrm{RN}}}, \Delta)$. By Remark \ref{inverse is the Poisson transform},
    $$Q^{-1}(x)=(\id \otimes \nu)\Delta(x), \quad x \in N_{\mathrm{RN}}.$$
    So,
    \begin{align*}
        0 \leq Q^{-1}(p)=(\id \otimes \nu)\Delta(p) &\leq (\id \otimes \nu)(p \otimes p+(1-p) \otimes (1-p))\\&=\nu(p)p+(1-\nu(p))(1-p).
    \end{align*}
    Since $Q^{-1}$ is isometric and $p$ and $1-p$ are orthogonal projections,
    $$1=\lVert p \rVert=\lVert Q^{-1}(p) \rVert \leq \max{\{\nu(p), 1-\nu(p)\}}.$$
    Thus $\nu(p)=0$ or $\nu(p)=1$. Since $p \neq 0$ and $\nu$ is faithful, we have $\nu(p)=1$. Since $\nu$ is faithful, we have $p=1$. Thus, $N_{\mathrm{RN}}=N_{\mathrm{RN}}p=\mathbb{C}p=\mathbb{C}$, and hence $\fH_{\mu}=\C$ as well. Since $(N \rtimes \G)_{\mathrm{RN}}=N_{\mathrm{RN}} \rtimes \G=L^{\infty}(\hat{\G})$, Proposition \ref{equivalent conditions for invariant state} implies that $\nu$ is an invariant state. Finally, since $\fH_{\mu}=\C$, it follows that $\G$ is amenable.
\end{proof}

\subsection{Relative Zimmer Amenability}
Let $\G$ be a unimodular discrete quantum group and let $N\subseteq\ell^\infty(\G)$ be a coideal. We say that the inclusion $N\subseteq\ell^\infty(\G)$ is relatively amenable if there exists an equivariant UCP map $(\ell^\infty(\G),\Delta)\to(N,\Delta|_N)$. This notion was developed in \cite{And24, AK24, KKSV22, DR25} for coideals of arbitrary discrete quantum groups and generalizes relative amenability as it was defined for closed subgroups of locally compact groups in \cite{CM14}. For non-unimodular discrete quantum groups, the relative amenability of $N\subseteq\ell^\infty(\G)$ is strictly weaker than the Zimmer amenability of $\Delta|_N$, whereas in our setting of unimodular discrete quantum groups, the two notions are equivalent (see \cite{AK24, DR25}). This inspires us to make the following definition.
\begin{defn}\label{Relative Amenability Definition}
    Let $(N,\alpha)$ be a $\G$-dynamical system. We say that $\alpha$ is relatively amenable if there exists an equivariant UCP map $(\ell^\infty(\G)\otimes N, \Delta\otimes\id)\to (\alpha(N),\Delta\otimes\id)$.
\end{defn}

In \cite[Theorem 4.7]{M18} it was shown that if $\G$ is a unimodular discrete quantum group, then $\G$ is amenable if and only if $\alpha$ is amenable and there exists an invariant state on $N$. Using the same argument as in the proof of \cite[Theorem 4.7, (2) $\implies$ (1)]{M18}, we see that this is equivalent to the condition that $\alpha$ is relatively amenable and there exists an invariant state on $N$.

\begin{prop}
    Let $\G$ be a unimodular discrete quantum group. Let $(N, \alpha)$ be a $\G$-dynamical system. Then the following conditions are equivalent.

    (1) $\G$ is amenable.

    (2) $\alpha$ is amenable and there exists an invariant state on $N$.

    (3) $\alpha$ is relatively amenable and there exists an invariant state on $N$.
\end{prop}
\begin{proof}
    (1) $\iff$ (2) This follows from \cite[Theorem 4.7]{M18}.

    (2) $\implies$ (3) This is immediate.

    (3) $\implies$ (1) The same argument as in \cite[Theorem 4.7, Proof of (2) $\implies$ (1)]{M18} still applies. Indeed, the proof of that Theorem uses only that $E_{\alpha}$ is equivariant and takes value in $\alpha(N)$.
\end{proof}

We now show that for an action of a classical discrete group $\G=G$ on a finite von Neumann algebra $N$, $\alpha$ is amenable if and only if it is relatively amenable, provided that $G$ is exact. In particular, if a classical exact discrete group $\G=G$ acts on a standard probability space, then the action is amenable if and only if it is relatively amenable.

Recall that a discrete group $G$ is called exact if its reduced group $C^{*}$-algebra $C_{r}^{*}(G)$ is an exact $C^{*}$-algebra. Also, recall that a von Neumann algebra $M$ is called finite if every isometry in $M$ is unitary. In particular, every commutative von Neumann algebra is finite, and so is every tracial von Neumann algebra. By \cite[Theorem 8.2.8]{KR86}, any finite von Neumann algebra $M$ admits a unique center-valued trace $T_{Z(M)}:M \to Z(M)$, which is a positive linear map satisfying

(i) $T_{Z(M)}(xy)=T_{Z(M)}(yx)$ for all $x, y \in M,$

(ii) $T_{Z(M)}(c)=c$ for all $c \in Z(M).$

Moreover, $T_{Z(M)}$ is a normal faithful UCP map satisfying
$$T_{Z(M)}(cx)=c T_{Z(M)}(x),$$
for every $x \in M$ and $c \in Z(M)$.

\begin{prop}\label{weakly amen. equiv to amen. for group and finite vNA case}
    Let $G$ be an exact discrete group, and let $(N,\alpha)$ be a $G$-dynamical system, where $N$ is a finite von Neumann algebra. Then $\alpha$ is amenable if and only if it is relatively amenable.
\end{prop}
\begin{proof}
    Note that we only need to show that relative amenability implies amenability of the action. By the discussion immediately preceding \cite[Definition 4.1]{M18}, it suffices to show that if there exists an equivariant UCP map $\Phi:\ell^{\infty}(G) \otimes N \to N$, then there exists an equivariant conditional expectation from $\ell^{\infty}(G) \otimes N$ onto $N$.
    
    Since $N$ is a finite von Neumann algebra, it admits the center-valued trace $T_{Z(N)}:N \to Z(N)$. By the uniqueness of the center-valued trace, $T_{Z(N)}$ is equivariant. Therefore,
$$E:=T_{Z(N)} \circ \Phi|_{\ell^{\infty}(G) \otimes Z(N)}:\ell^{\infty}(G) \otimes Z(N) \to Z(N)$$
    is an equivariant UCP map. Let $M:\ell^{\infty}(G) \to Z(N)$ be the UCP map defined by $M(f)=E(f \otimes 1)$ for every $f \in \ell^{\infty}(G)$. Since $E$ is equivariant, so is $M$.

    Since $M:\ell^{\infty}(G) \to Z(N)$ is an equivariant UCP map, by \cite[Proposition 3.16]{BEW22}, there exists an equivariant conditional expectation from $\ell^{\infty}(G) \otimes N$ onto $N$. Hence, $\alpha$ is amenable.
\end{proof}
\begin{rem}
    In the previous proposition, the assumption that $G$ is exact cannot be dropped. For a discrete group $\G=G$, consider the universal $G$-$W^{*}$-dynamical system $(C(\partial_{F}G)^{**}, \alpha_{F}^{**})$ associated with the Furstenberg boundary $(C(\partial_{F}G), \alpha_{F})$ (see \cite{KK14} for a definition). Then it is straightforward to check that the action $\alpha_{F}^{**}$ is relatively amenable. Note that $C(\partial_{F}G)^{**}$ is commutative, and hence it is a finite von Neumann algebra. Assume that the action $\alpha_{F}^{**}$ is amenable. It follows that the action of $G$ on its Furstenberg boundary $\partial_{F}G$ is amenable. However, by \cite[Theorem 4.5]{KK14}, the action of $G$ on $\partial_{F}G$ is amenable if and only if $G$ is exact. This implies that the assumption $G$ is exact in the previous proposition is indispensable. Moreover, under the remaining hypotheses of that proposition, this assumption cannot be reduced. In addition, the argument presented in this remark provides an alternative proof of \cite[Theorem 4.5]{KK14}.
\end{rem}

For the rest of this subsection, we again assume that $\G$ is a unimodular discrete quantum group and focus on the relationship between the relative amenability of an action and the maximality of the Furstenberg entropy. First, we show that maximal Furstenberg entropy always implies relative amenability. To this end, we use the following basic characterization.
\begin{prop}\label{Weak Amenability Equiv Conditions}
    Let $(N,\alpha)$ be a $\G$-dynamical system. Then $\alpha$ is relatively amenable if and only if there exists an equivariant UCP map $(\ell^\infty(\G),\Delta)\to (N,\alpha)$.
\end{prop}
\begin{proof}
    Suppose that $\alpha$ is relatively amenable. The composition of the canonical equivariant UCP maps 
    $$(\ell^\infty(\G),\Delta)\to (\ell^\infty(\G)\otimes N, \Delta\otimes\id)\to (\alpha(N),\Delta\otimes\id)\to (N,\alpha)$$
    is an equivariant UCP map.
    
    Conversely, let $\Psi : (\ell^\infty(\G),\Delta)\to (N,\alpha)$ be an equivariant UCP map. Then
$$\id\otimes\Psi : (\Delta(\ell^\infty(\G)),\Delta\otimes\id)\to (\alpha(N),\Delta\otimes\id)\subseteq (\ell^\infty(\G)\otimes N,\Delta\otimes\id)$$
    is an equivariant UCP map. Hence, by the $\G$-injectivity of $\ell^\infty(\G)$ \cite[Proposition 4.14]{KKSV22}, there exists an equivariant UCP map $\Phi:(\ell^\infty(\G)\otimes N, \Delta\otimes\id)\to (\Delta(\ell^\infty(\G)),\Delta\otimes\id)$. Composing this map with the equivariant UCP map $\id \otimes \Psi$, we obtain an equivariant UCP map
$$(\id \otimes \Psi) \circ\Phi:(\ell^\infty(\G)\otimes N,\Delta\otimes\id)\to (\alpha(N),\Delta\otimes\id).$$
    Thus, $\alpha$ is relatively amenable.
\end{proof}
\begin{prop}\label{max Furstenberg entropy implies weak amenability}
    Let $\mu\in \Prob(\G)$ be nondegenerate with finite entropy. Let $(N,\alpha)$ be a $\G$-dynamical system with a normal faithful $\mu$-stationary state $\nu$ on $N$. If $h_\mu(\nu) = h(\mu)$, then $\alpha$ is relatively amenable.
\end{prop}
\begin{proof}
    By Theorem~\ref{equiv. condis. for max Furstenberg entropy}, there exists a $(\Delta,\alpha)$-equivariant state-preserving UCP map $\fP_0 :(\fH_\mu, \zeta_{\mu})\to (N,\nu)$. Let $\Psi : (\ell^\infty(\G),\Delta)\to (\fH_\mu, \Delta|_{\fH_\mu})$ denote the associated equivariant conditional expectation. Then
$$\fP_0\circ\Psi : (\ell^\infty(\G),\Delta)\to (N,\alpha)$$
    is an equivariant UCP map, showing that $\alpha$ is relatively amenable by Proposition~\ref{Weak Amenability Equiv Conditions}.
\end{proof}
As another consequence, we can show that relative amenability and amenability are equivalent in the case of coideals.
\begin{cor}\label{coideal relatively amenability}
    Let $N\subseteq\ell^\infty(\G)$ be a coideal. Then $\Delta|_N$ is relatively amenable if and only if it is amenable.
\end{cor}
\begin{proof}
    First, we remark that using a similar proof as the one of Proposition~\ref{Weak Amenability Equiv Conditions}, it can be checked that $\Delta|_N$ is amenable if and only if there exists an equivariant UCP conditional expectation $(\ell^\infty(\G),\Delta)\to (N,\Delta|_N)$.

    Suppose that $\Delta|_N$ is relatively amenable. By Proposition~\ref{Weak Amenability Equiv Conditions}, there exists an equivariant UCP map $(\ell^\infty(\G), \Delta)\to (N,\Delta|_N)$, i.e., $N\subseteq\ell^\infty(\G)$ is relatively amenable in the sense of \cite{AK24}. By \cite[Theorem 6.2 (Definition 2.8)]{AK24}, $\Delta|_N$ is amenable. The converse is trivial.
\end{proof}

\begin{example}\label{Poisson Boundaries Examples}
    For the discrete group case, \cite[Example 3.21]{Jan26} showed that the Furstenberg entropy of the dynamical system given by the crossed product of the Poisson boundary is maximal, while the action may not be amenable. We generalize these arguments to unimodular discrete quantum groups. Let $\mu \in \Prob(\G)$ be nondegenerate with finite entropy. Consider the $\G$-dynamical system $(\fH_{\mu}\rtimes\G,\alpha=\Delta^{l}\otimes\id)$. Let $\nu=\widetilde{\zeta_{\mu}}$ be the state on $\fH_{\mu}\rtimes\G$. Since $\G$ is unimodular, $\nu$ is a normal faithful $\mu$-stationary state on $\fH_{\mu}\rtimes\G$. Since $(\fH_{\mu},\zeta_{\mu})\cong(\Delta(\fH_{\mu}),\nu|_{\Delta(\fH_{\mu})})$ and $\fH_{\mu}\rtimes\G\cong\fB_{\omega_{1,1}\triangleleft\mu}$ is RN-irreducible (in the sense of \cite[Definition 4.1]{Zho25}), it follows that $\Delta(\fH_{\mu})\rtimes\G$ is also RN-irreducible and has maximal Furstenberg entropy. By considering the inclusion $(\Delta(\fH_{\mu}),\nu|_{\Delta(\fH_{\mu})})\subset(\fH_{\mu}\rtimes\G,\nu)$, \cite[Theorem 3.6]{Zho24b} implies that $h_{\mu}(\nu)=h(\mu)$ and $(\fH_{\mu}\rtimes\G)_{\mathrm{RN}}=\Delta(\fH_{\mu})$, where $(\fH_{\mu}\rtimes\G)_{\mathrm{RN}}$ is the $\G$-Radon--Nikodym factor of $(\fH_{\mu}\rtimes\G,\nu)$. Also, Proposition \ref{max Furstenberg entropy implies weak amenability} implies that $\alpha$ is relatively amenable. This fact can also be deduced directly. Let $E:(\ell^{\infty}(\G),\Delta)\to(\fH_{\mu},\Delta)$ be an equivariant conditional expectation. Then $\Delta \circ E:(\ell^{\infty}(\G),\Delta)\to(\fH_{\mu}\rtimes\G,\alpha)$ is an equivariant UCP map. On the other hand, from \cite[Corollary 6.3]{DR26} it follows that $\alpha$ is amenable if and only if $\G$ is amenable.
\end{example}

For nondegenerate $\mu \in \Prob(\G)$, we say that $\fH_{\mu}$ is $\mu$-unique stationary if there exists a weakly dense $\G$-$C^{*}$-subalgebra $A \subset \fH_{\mu}$, that is, $\Delta(A) \subset M(c_0(\G) \otimes_{\min} A)$ and $\overline{\textrm{span}}\{(c_{0}(\G) \otimes 1)\Delta(A)\}=c_0(\G) \otimes_{\textrm{min}} A$, such that $\zeta_{\mu}|_{A}$ is the unique $\mu$-stationary state on $A$. We show that under this assumption, the converse of Proposition \ref{max Furstenberg entropy implies weak amenability} is also valid.

\begin{thm}\label{unique stationary case max Furstenberg entropy equiv. weak amenability}
    Let $\mu \in \Prob(\G)$ be nondegenerate with finite entropy. Let $(N,\alpha)$ be a $\G$-dynamical system with a normal faithful $\mu$-stationary state $\nu$ on $N$. Suppose that $\fH_{\mu}$ is $\mu$-unique stationary. Then $\alpha$ is relatively amenable if and only if $h_{\mu}(\nu)=h(\mu)$.
\end{thm}
\begin{proof}
    By Proposition \ref{max Furstenberg entropy implies weak amenability}, we only need to show that if $\alpha$ is relatively amenable, then $h_{\mu}(\nu)=h(\mu)$. Suppose that $\alpha$ is relatively amenable. We use arguments similar to \cite[Proof of Corollary 4.9]{Zho25}. Let $A$ be a weakly dense $\G$-$C^{*}$-subalgebra of $\fH_{\mu}$ such that $\zeta_{\mu}|_{A}$ is the unique $\mu$-stationary  state on $A$. Let $\Phi_{1}:(A, \Delta) \to (\ell^{\infty}(\G), \Delta)$ be an equivariant UCP map; for instance, one may take the Poisson transform associated with any state on $A$. Since $\alpha$ is relatively amenable, Proposition \ref{Weak Amenability Equiv Conditions} yields an equivariant UCP map $\Phi_2:(\ell^{\infty}(\G), \Delta) \to (N, \alpha)$. Then
    $$\Phi:=\Phi_2 \circ \Phi_1:(A, \Delta) \to (N, \alpha)$$
    is an equivariant UCP map. Since $\nu$ is $\mu$-stationary, the state $\nu\circ\Phi$ is $\mu$-stationary on $A$. Since $\zeta_{\mu}|_{A}$ is the unique $\mu$-stationary state on $A$, we obtain $\zeta_{\mu}|_{A}=\nu \circ \Phi$. Thus $\Phi:(A,\zeta_{\mu}|_A)\to(N,\nu)$ is state-preserving and extends to a state-preserving equivariant UCP map $\tilde{\Phi}:(\fH_{\mu}, \zeta_{\mu}) \to (N, \nu)$. Therefore, by Theorem \ref{equiv. condis. for max Furstenberg entropy}, we have $h_{\mu}(\nu)=h(\mu)$.
\end{proof}

In the special case of $N_{\mathrm{RN}}=N$, where $\fH_\mu$ is $\mu$-unique stationary, we obtain the following. Note that for any $\mu$-boundary $\fH_0$, we have $(\fH_0)_{\mathrm{RN}}=\fH_0$, since $\fH_0\rtimes\G$ is RN-irreducible.

\begin{cor}
    Let $\mu \in \Prob(\G)$ be nondegenerate with finite entropy. Let $(N,\alpha)$ be a $\G$-dynamical system with a normal faithful $\mu$-stationary state $\nu$ on $N$. Suppose that $\fH_{\mu}$ is $\mu$-unique stationary and that $N_{\mathrm{RN}}=N$. Then the following conditions are equivalent.

    (1) $\alpha$ is amenable.

    (2) $\alpha$ is relatively amenable.

    (3) $h_{\mu}(\nu)=h(\mu)$.

    (4) There exists a state-preserving equivariant $*$-isomorphism $\fP_{0}:(\fH_{\mu}, \zeta_{\mu}) \to (N, \nu)$.

    In particular, if $(N,\nu)=(\fH_0,\zeta_0)$ is a $\mu$-boundary, then the above equivalent conditions hold if and only if $\fH_0=\fH_{\mu}$.
\end{cor}
\begin{proof}
    (1) $\implies$ (2) This is immediate.

    (2) $\iff$ (3) This follows from Theorem \ref{unique stationary case max Furstenberg entropy equiv. weak amenability}.

    (3) $\iff$ (4) This follows from Theorem \ref{equiv. condis. for max Furstenberg entropy}.

    (4) $\implies$ (1) This follows from \cite[Theorem 5.4]{M18}.

    The last assertion follows from Theorem \ref{Entropies and Dynamical Systems}.
\end{proof}
\begin{example}
    Let $(\G, F)$ be a finitely generated discrete quantum group. Its dual $\hat\G$ is a compact matrix quantum group, with fundamental representation $u\in \Rep(\hat\G)$ such that $u \cong \oplus_{v\in F}v$. The state $\mu_1 = \frac{1}{n_u}\mathrm{tr}_u\in \Prob(\Irr(\hat\G))$ is nondegenerate and has finite entropy. As discussed in Examples~\ref{Poisson Boundaries Examples}, $\fH_{\mu_1}\rtimes\G$ has maximal Furstenberg entropy and its action $\alpha$ is relatively amenable but $\alpha$ is not amenable unless $\G$ is amenable. We highlight concrete examples below which have the additional property that $\fH_\mu$ is unique $\mu$-stationary. Then we can deduce that $\fH_\mu\rtimes\G$ has maximal Furstenberg entropy using Theorem~\ref{unique stationary case max Furstenberg entropy equiv. weak amenability}.

    In the different examples below, we will also point out the relation between $\fH_{\mu_1}$ and the absolutely harmonic elements $H^\infty(\G)$; see the paragraph above \cite[Lemma 3.5]{HHN22} for the definition of $H^\infty(\G)$ and for the notion of ergodicity we are discussing next. When $\mu\in \Prob(\Irr(\hat\G))$ is an ergodic probability measure, we have that $\fH_\mu = H^\infty(\G)$, meaning that $\fH_\mu$ is independent of the choice of ergodic probability measure $\mu$ on $\Irr(\hat\G)$.
    \begin{enumerate}
        \item Let $N\geq 3$ and let $\G = \mathbb{F} O_N := \widehat{O^+_N}$ be the free orthogonal discrete quantum group, which is dual to the free orthogonal compact matrix quantum group due to van Daele and Wang in \cite{vDW96}. It was shown in \cite[Theorem 7.2]{KKSV22} that $\fH_{\mu_1}$ is unique $\mu_1$-stationary. Additionally, $\mu_1$ is ergodic: $O^+_N$ has commutative fusion rules thanks to \cite[Theorem 4]{Ban97} and so $\mu_1$ is ergodic by \cite[Proposition 4.2.21]{V08}.

        \item Let $N\geq 3$ and let $\G = \mathbb{F} U_N := \widehat{U^+_N}$ be the free unitary discrete quantum group, which is dual to the free unitary compact matrix quantum group due to van Daele and Wang \cite{vDW96}. It was shown in \cite[Corollary 5.6]{AV25} that $\fH_{\mu_1}$ is unique $\mu_1$-stationary. This time, $\mu_1$ is not ergodic, as can be seen using the remarks following \cite[Theorem 3.21]{HHN22}. 
    \end{enumerate}
\end{example}

Recall that for an action of a discrete group $G$ on a von Neumann algebra $N$, if $\mu \in \Prob(G)$ is nondegenerate and $\nu$ is a normal faithful $\mu$-stationary state on $N$, by \cite[Theorem 3.15]{Jan26}, maximality of the Furstenberg entropy implies amenability of the action, provided that $Z(N_{\mathrm{RN}}) \subset Z(N)$. In particular, the condition $Z(N_{\mathrm{RN}}) \subset Z(N)$ is automatically satisfied if $\nu$ is tracial (\cite[Corollary 3.16]{Jan26}). We show that this condition is also automatically satisfied if $N$ is a finite von Neumann algebra.

\begin{prop}\label{group and finite vNA case, max Furstenberg entropy implies amenability}
    Let $G$ be a discrete group, and let $\mu \in \Prob(G)$ be nondegenerate with finite entropy. Let $(N, \alpha)$ be a $G$-dynamical system, where $N$ is a finite von Neumann algebra. Let $\nu$ be a normal faithful $\mu$-stationary state on $N$. Let $T_{Z(N)}:N \to Z(N)$ be the center-valued trace, and let $\tau=\nu\circ T_{Z(N)}$. Then $\tau$ is a normal faithful $\mu$-stationary tracial state on $N$, $N_{\mathrm{RN}} \subset Z(N)$, and $h_{\mu}(\nu)=h_{\mu}(\tau)=h_{\mu}(\nu|_{Z(N)})$. Moreover, the following hold:
    
    (1) If in addition $h_{\mu}(\nu)=h(\mu)$, then $\alpha$ is amenable.
    
    (2) If in addition $N$ is a $\mathrm{II}_1$-factor, then $\nu$ and $\tau$ are invariant states.
\end{prop}
\begin{proof}
    By the uniqueness of the center-valued trace, $T_{Z(N)}$ is equivariant, which implies that $\tau$ is a normal faithful $\mu$-stationary tracial state on $N$. By \cite[Proposition 2.7]{BBHP22}, we obtain a normal faithful conditional expectation $E_{\mu}:N\to N^{\alpha}$ satisfying $\nu=\nu\circ E_{\mu}$ and $\tau=\tau\circ E_{\mu}$. By \cite[Corollary IX.4.22]{T03}, it follows that $(D\nu:D\tau)_t \in N^{\alpha}$, for all $t \in \R$. In other words, $\alpha_g\bigl((D\nu:D\tau)_t)=(D\nu:D\tau)_t$ for all $g\in G$ and $t\in\R$. Since $\tau$ is a normal faithful tracial state on $N$, it follows that $(D(\tau\circ \alpha_g):D\tau)_t=\Bigl(\frac{d(\tau\circ\alpha_g)}{d\tau} \Bigr)^{it} \in Z(N)$, for all $g \in G$ and $t \in \R$. Combining these arguments with the chain rule for Connes cocycle derivatives, we obtain
\begin{align*}
        (D(\nu\circ\alpha_g):D\nu)_t&=(D(\nu\circ\alpha_g):D(\tau\circ\alpha_g))_t(D(\tau\circ\alpha_g):D\tau)_t(D\tau:D\nu)_t\\&=\alpha_{g^{-1}}\bigl((D\nu:D\tau)_t\bigr)(D\tau:D\nu)_t(D(\tau\circ\alpha_g):D\tau)_t\\&=(D\nu:D\tau)_t(D\nu:D\tau)_t^*(D(\tau\circ\alpha_g):D\tau)_t=(D(\tau\circ\alpha_g):D\tau)_t \in Z(N),
\end{align*}
    for all $g \in G$ and $t \in \R$. Hence $N_{\mathrm{RN}} \subset Z(N)$. Combining the previous calculation with \cite[Theorem 3.6]{Zho24b}, we also obtain that the $G$-Radon--Nikodym factors of $(N,\nu)$ and $(N,\tau)$ coincide and $h_{\mu}(\nu)=h_{\mu}(\tau)=h_{\mu}(\nu|_{Z(N)})$.
    
    (1) If in addition $h_{\mu}(\nu)=h(\mu)$, it follows from \cite[Theorem 3.15]{Jan26} that $\alpha$ is amenable.
    
    (2) If in addition $N$ is a $\mathrm{II}_1$-factor, then $h_{\mu}(\nu)=h_{\mu}(\tau)=h_{\mu}(\nu|_{\C})=0$. Hence, by Proposition \ref{equivalent conditions for invariant state}, $\nu$ and $\tau$ are invariant states. 
\end{proof}

Combining the above proposition with Proposition \ref{amenability implies weak containment} and Theorem \ref{weak containment Implies Max Furstenberg Entropy}, we can extend \cite[Corollary 3.17]{Jan26} to the finite von Neumann algebra case. Similarly, combining the above proposition with Theorem \ref{unique stationary case max Furstenberg entropy equiv. weak amenability}, we obtain the following characterization.

\begin{cor}\label{discrete group, finite vNA, unique stationary boundary}
    Let $G$ be a discrete group, and let $\mu \in \Prob(G)$ be nondegenerate with finite entropy. Let $(N, \alpha)$ be a $G$-dynamical system, where $N$ is a finite von Neumann algebra. Let $\nu$ be a normal faithful $\mu$-stationary state on $N$. Suppose that the $\mu$-Poisson boundary $(B, \nu_{B})$ is $\mu$-unique stationary. Then the following conditions are equivalent.

    (1) $\alpha$ is amenable.

    (2) $\alpha$ is relatively amenable.

    (3) $h_{\mu}(\nu)=h(\mu)$.
\end{cor}

{\small\bibliography{references}}
\bibliographystyle{amsplain}
\renewcommand*{\bibname}{References}

\end{document}